\documentclass[11pt]{amsart}
\usepackage[a4paper,margin=20mm]{geometry}
\usepackage{amsmath,amssymb,amsthm,mathtools}
\usepackage{enumitem}
\usepackage{microtype}
\usepackage[hidelinks]{hyperref}
\usepackage{xcolor}
\usepackage{tikz,pgfplots}
\usepackage{algorithm}
\usepackage{algpseudocode}
\usepgfplotslibrary{groupplots}
\usetikzlibrary{plotmarks}
\usepackage{float}
\newcommand{\convergenceslopeline}[3]{%
  \expanded{\noexpand\convergenceslopelinedraw#1\noexpand\relax{#2}{#3}}%
}

\def\convergenceslopelinedraw#1,#2\relax#3#4{%
  \begingroup
  \pgfkeys{/pgf/fpu=true,/pgf/fpu/output format=sci}%
  \pgfmathparse{(#2)*((#3)/(#1))^(-(#4))}%
  \edef\drawconvergenceslope{%
    \endgroup
    \noexpand\draw[black,densely dotted,thick]
      (axis cs:#1,#2) -- (axis cs:#3,\pgfmathresult)
      node[below=1pt,inner sep=0pt,font=\noexpand\tiny] {$N^{-#4}$};%
  }%
  \drawconvergenceslope
}

\newtheorem{theorem}{Theorem}[section]
\newtheorem{lemma}[theorem]{Lemma}
\newtheorem{proposition}[theorem]{Proposition}

\newtheorem{assumption}[theorem]{Assumption}
\newtheorem{example}[theorem]{Example}

\newcommand{\Caputo}[1][\alpha]{{}^{\mathrm C}\!D_{0}^{#1}}
\newcommand{\RLder}[1][1-\alpha]{D_{0}^{#1,\mathrm{RL}}}
\newcommand{\Dalpha}{\partial^\alpha_t}
\newcommand{\RLint}[1]{J_{0}^{#1}}
\newcommand{\TT}{\mathcal T}
\newcommand{\Th}{\widehat{\TT}}
\newcommand{\PP}{\mathcal P}
\newcommand{\R}{R_{\TT}}
\newcommand{\Rh}{R_{\widehat{\TT}}}

\newcommand{\norm}[1]{\left\lVert #1\right\rVert}
\newcommand{\skp}[2]{\left(#1,#2\right)_{L^2(0,T)}}

\title{Optimal time-stepping for Caputo differential equations}
\author{Markus Faustmann, Michael Feischl, David Niederkofler}
\thanks{This research was funded in part by the Austrian 
Science Fund (FWF) project
\href{https://www.fwf.ac.at/en/research-radar/10.55776/PAT1917426}{10.55776/PAT1917426}
(standalone project PAT1917426 ``Computational fractional diffusion'') and by the
ERC grant OPTIMAL (grant agreement No. 101125225).
AI tools were used to help with the formal arguments, to create the implementation and numerical examples as well as to identify mistakes and typographical errors. The authors take full responsibility for the content.}
\date{}

\begin{document}

\begin{abstract}
We study adaptive time discretization of nonlinear differential equations
involving Caputo derivatives of order $\alpha\in(0,1)$. We use a
Petrov--Galerkin formulation with fractional integrals of piecewise
polynomials as trial functions and construct a reliable weighted
residual error estimator and prove rate optimality of
an adaptive algorithm based on D\"orfler marking and locally balanced
mesh refinement. Optimality is understood
relative to the best algebraic decay of the estimator over admissible
meshes with respect to the number of degrees of freedom. The analysis combines uniform bounds for discrete solutions,
weighted fractional inverse estimates, and a mesh-independent
$T$-monotonicity argument yielding quasi-orthogonality.
\end{abstract}
\maketitle

\section{Introduction}

Differential equations with fractional-order derivatives provide a useful modeling tool to describe evolution processes with memory. Equations of this type arise in the description of viscoelastic material behaviour, the interaction of mechanical systems 
with fluids and problems in computational finance, \cite{Die2010}, as well as in the semi-discretization of fractional diffusion evolution problems.
In contrast to classical
ordinary differential equations, their dynamics depend on the entire
solution history through a weakly singular integral operator. 
In this article, we consider
nonlinear initial-value problems involving the fractional Caputo derivative,
\[
  \Caputo u(t)=f(t,u(t)),
  \qquad t\in(0,T),\qquad u(0)=u_0,
\]
where $0<\alpha<1$ and $f$ may depend on $u$ nonlinearly. Classical solution theory for problems of this type is developed in \cite{Die2010}. 

Apart from specialized cases, closed form solutions to fractional ODEs are not available and numerical methods have to be employed. For an overview of numerical methods and the computational
difficulties associated with fractional ordinary differential equations
we refer to \cite{Gar2018,JLZ2019}.

Several established approaches approximate fractional initial-value
problems through their equivalent Volterra integral equations.
These include fractional predictor-corrector methods
\cite{DFF2002} and fractional linear multistep methods based on
discretized fractional calculus \cite{Lub1986}. The currently most popular approaches directly discretize the Caputo derivative by means of piecewise polynomial interpolation, which leads to the L1 scheme \cite{JLZ2016} and higher-order L2-type formulas, \cite{Ali2015}.

A central difficulty is the limited temporal regularity of fractional
evolution problems. Even smooth data may produce solutions with weak
singularities at the initial time. Consequently, convergence estimates
that assume bounded classical time derivatives may not describe the
behavior of a method for generic problem data. This issue is examined
for the L1 scheme in \cite{JLZ2016}, while \cite{SOG2017} derives sharp
regularity estimates and shows how a-priori temporal mesh grading compensates for
the initial singularity. Extensions to nonlinear problems with sharp estimates were developed, e.g., in \cite{JLZ2018,Kop2020,KK2026}. We also mention approaches based on finite differences \cite{SOG2017}, spectral collocation methods \cite{ZZK2015} and discontinuous Petrov--Galerkin time discretizations for fractional diffusion equations on graded meshes, \cite{MAF2014}.

Prescribed mesh grading, however, is only effective when the precise singular behavior of solutions
is known in advance. A-posteriori error estimation offers a useful alternative, where
the computed approximation determines where additional time steps are needed, which leads to adaptive time discretization methods. 
Pointwise-in-time residual bounds and adaptive temporal mesh
construction were developed in \cite{Kop2022} and extended to higher-order
discretizations in \cite{FK2023}.
For time-fractional subdiffusion problems, \cite{BM2022}
derive a-posteriori bounds for the L1 scheme and convolution quadrature.  

In this work, we consider, inspired by the article \cite{FN2025} on optimal time stepping for classical ODEs, an adaptive algorithm for a Petrov--Galerkin formulation of the fractional differential equation. The chosen Petrov--Galerkin formulation is based on the operator adapted  spaces $\RLint{\alpha} \mathcal{P}^p(\mathcal T) \times \mathcal{P}^p(\TT)$, where $\RLint{\alpha}$
denotes the Riemann--Liouville fractional integral and $\mathcal{P}^p(\TT)$ is the space of piecewise polynomials of degree $p$ on a mesh $\TT$. A lowest order space-time discretization of this type has been considered for the linear fractional heat equation in \cite{DJLPZ2018}. The operator adapted approach is particularly natural here, as a classical $\mathcal P^{p+1}/\mathcal{P}^p$-Petrov--Galerkin approach fails to be inf-sup stable for all parameters $\alpha \in (0,1)$.

\subsection{Contribution}
Based on the operator adapted Petrov--Galerkin formulation, we consider an adaptive refinement loop of the standard 
\begin{align*}
\boxed{\rm SOLVE}--\boxed{ \rm ESTIMATE}--\boxed{\rm MARK}--\boxed{\rm REFINE}
\end{align*}
type steered by a weighted error estimator of residual type, which combines 
ideas from \cite{FMP2021,FN2025}. 

The main question, which fundamentally differs from the approach of \cite{FK2023}, addressed here is rate optimality of the adaptive refinement algorithm: we compare the decay of its
estimator with the best decay attainable over admissible meshes of
comparable cardinality and show a rate optimal behavior in terms of estimator versus degrees of freedom. 
We mention that a similar strategy of piecewise-polynomial representation of
the Caputo derivative is used in the collocation schemes in \cite{FK2026}, where pointwise-in-time residual bounds to select time steps for a prescribed error tolerance are used. While there the equation is enforced at selected time nodes, we impose Galerkin orthogonality on each time interval. The resulting zero mean of the residual allows us to bound the
error in the fractional norm by a weighted norm of the cellwise residual derivative.

The analysis follows the
axioms-of-adaptivity framework \cite{CFPP2014} and extends the ODE analysis from \cite{FN2025} to nonlinear ODEs with memory contributions of Caputo type. In comparison to the classical ODE case, the axiom on stability on unrefined elements requires an $L^\infty$-bound for the discrete solution as well as a novel inverse estimate for the Caputo operator, which is shown using a splitting into local and history contributions using stability of the Hardy--Littlewood maximal operator, \cite{Ste1970}. This technical contribution may be of independent interest.

A main ingredient in the axioms-of-adaptivity framework is so called quasi-orthogonality. Its relation to inf-sup stability for time-dependent problems is developed in \cite{Fei2022}, while the recent preprint \cite{FN2026} established that this is a geometric property and can be reduced to a generalization of strong monotonicity of the nonlinear operator, so called $T$-monotonicity. For our model problem, we establish $T$-monotonicity with uniform constants across the adaptive mesh hierarchy, which also directly implies the axiom on discrete reliability. 

\subsection{Structure of the paper}

The present paper is structured as follows: 
Section~\ref{sec:main_results} introduces the continuous and discrete Petrov--Galerkin
formulations, the adaptive algorithm, and the main optimality result.
Section~\ref{sec:Tmonotonicity} establishes $T$-monotonicity and uniform boundedness of the
discrete solutions. Section~\ref{sec:reliability} proves reliability of the weighted
residual estimator and derives the fractional inverse estimates. Finally, 
Section~\ref{sec:optimality} verifies the axioms of adaptivity and completes the
optimality analysis. We finish the paper with some numerical examples in Section~\ref{sec:numerics} that support the optimality theorem. In the appendix, we provide an example that shows instability of a classical $\mathcal{P}^1/\mathcal{P}^0$-Petrov--Galerkin method for small $\alpha$, which additionally explains our choice of operator adapted discrete spaces.

\subsection{Fractional derivatives and integrals}
We recall the following well-known identities of fractional calculus from \cite{Die2010}.
Let $\alpha \in (0,1)$ and $0\leq a<t \leq T$. For $u \in L^1(0,T)$ we define the Riemann--Liouville fractional integral $J_a^\alpha$ by
\begin{align*}
J_a^\alpha u(t):=\frac1{\Gamma(\alpha)}
 \int_a^t(t-s)^{\alpha-1}u(s)\,ds,
\end{align*}
where $\Gamma(\cdot)$ denotes the Gamma function. Actually it holds that $\RLint{\alpha}:L^2(0,T)\to L^2(0,T)$ is linear, continuous and compact for each $\alpha>0$ and we have the following stability estimate, cf. \cite{NOS2016},
\begin{align}\label{eq:IalphaL2}
 \norm{\RLint{\alpha} v}_{L^2(0,T)}
 &\le \frac{T^\alpha}{\Gamma(1+\alpha)}\norm v_{L^2(0,T)}. 
\end{align}
For $a=0$, the Riemann--Liouville fractional derivative of order $\alpha$ is defined by
\begin{align*}
 \RLder[\alpha] u := \frac{d}{dt}\RLint{1-\alpha} u,
\end{align*}
whenever $\RLint{1-\alpha}u$ is differentiable almost everywhere. Following \cite[Definition 3.2]{Die2010}, we define the Caputo fractional derivative of $u \in C([0,T])$ by
\begin{align}\label{eq:caputo_def}
 \Caputo u := \RLder[\alpha](u - u(0)),
\end{align}
whenever the right-hand side exists almost everywhere. In particular, this definition does not require $u$ to be differentiable. For $u \in W^{1,1}(0,T)$, it reduces to the classical representation
\begin{align*}
 \Caputo u = \RLint{1-\alpha}\frac{du}{dt},
\end{align*}
see \cite[Theorem 3.1]{Die2010}. Moreover, the Caputo derivative is a left-inverse of the Riemann--Liouville integral, i.e., $\Caputo \RLint{\alpha} u = u$ for all $u \in C([0,T])$, see \cite[Theorem 3.7]{Die2010}.
\section{Problem formulation and main results}
\label{sec:main_results}

For fixed $\alpha \in (0,1)$, we consider fractional differential equations of the following form: find $u: [0,T] \rightarrow \mathbb{R}^d$ such that 
\begin{align}\label{eq:frac_diff}
  \begin{split}
    \Caputo u(t)&=f(t,u(t)),\qquad t \in (0,T] \\
 u(0)&=u_0,
  \end{split}
\end{align}
with $f : [0,T]\times \mathbb{R}^d \rightarrow \mathbb{R}^d$ that satisfies the following assumptions.

\begin{assumption} \label{ass:f}
For the map $f : [0,T]\times \mathbb{R}^d \rightarrow \mathbb{R}^d$,
we assume that
\begin{enumerate}
\item $f$ is continuous on $[0,T]\times \mathbb{R}^d$.

\item $f$ is Lipschitz continuous in the second argument
\begin{align*}
    |f(t,y_1)-f(t,y_2)| \leq L_1 |y_1-y_2|,
\end{align*}
for all $y_1,y_2 \in \mathbb{R}^d$ and all $t \in [0,T]$.

\item $f$ is Lipschitz continuously differentiable, i.e.
\begin{align*}
    |\nabla f(t_1,y_1)- \nabla f(t_2,y_2)| \leq L_2 (|t_1-t_2|+|y_1-y_2|),
\end{align*}
for all $t_1, t_2 \in [0,T]$ and $y_1,y_2 \in \mathbb{R}^d.$
\end{enumerate}
\end{assumption}
\noindent
 By \cite[Theorem 6.8]{Die2010}, items 1 and 2 of Assumption~\ref{ass:f} guarantee that \eqref{eq:frac_diff} admits a unique solution $u \in C([0,T])$ with $\Caputo u \in C([0,T])$.

\subsection{Petrov--Galerkin formulation of fractional ODEs}
Definition \eqref{eq:caputo_def} is pointwise and therefore not directly suited for a variational formulation. To obtain a Hilbert space setting, we use that \eqref{eq:frac_diff} is equivalent to the Volterra integral equation
\begin{align*}
 u = u_0 + \RLint{\alpha} f(\cdot,u),
\end{align*}
see \cite[Lemma 6.2]{Die2010}; in particular, $u-u_0$ lies in the range of $\RLint{\alpha}$. By the semigroup property, $\RLint{1-\alpha}\RLint{\alpha} = \RLint{1}$, which is injective. Hence $\RLint{\alpha}$ is injective as well and thus a bijection from $L^2(0,T)$ onto its range. This motivates the definition of the homogeneous space
\begin{align*}
 X^\alpha:=\RLint{\alpha} L^2(0,T),\qquad
 \norm{w}_{X^\alpha}:=\norm{(\RLint{\alpha})^{-1} w}_{L^2(0,T)},
\end{align*}
and of the operator
\begin{align*}
 \Dalpha: X^\alpha \rightarrow L^2(0,T), \qquad
 \Dalpha w := (\RLint{\alpha})^{-1} w.
\end{align*}
For the function space $X^\alpha$, we observe:
\begin{itemize}
\item For functions $w=\RLint{\alpha} v$ the norm reduces to the $L^2$-norm, i.e., $\norm{w}_{X^\alpha}=\norm{v}_{L^2(0,T)}$.
\item Inequality \eqref{eq:IalphaL2} acts as a Poincar\'e inequality on $X^\alpha$ and thus the norms 
$$
\norm{\Dalpha w}_{L^2(0,T)} \qquad \text{and} \qquad \norm{\Dalpha w}_{L^2(0,T)}+\norm{w}_{L^2(0,T)}
$$
are equivalent on $X^\alpha$.
\item By \cite{GLY2015} there holds 
$$
X^\alpha = \begin{cases} H^\alpha(0,T) & \alpha \in (0,1/2) \\ 
                         \{v\in H^{1/2}(0,T)\;:\; \int_0^T \frac{|v(t)|^2}{t} dt<\infty \} & \alpha = 1/2 \\
                         \{v \in H^\alpha(0,T) \;:\; v(0) = 0\} & \alpha \in (1/2,1)
            \end{cases},
$$
where $H^\alpha$ is the standard fractional Sobolev space defined via the Sobolev-Slobodecki norm.  
\end{itemize}
The following proposition shows that $\Dalpha$ coincides with the Caputo derivative for sufficiently regular functions vanishing at $t=0$.
\begin{proposition}
\label{pro:caputo-consistency}
Let $u\in W^{1,1}(0,T)$ with $u(0) = 0$ and assume $\Caputo u \in L^2(0,T)$.
Then, $u \in X^\alpha$ and $\Dalpha u = \Caputo u$  in $L^2(0,T)$.
\end{proposition}

\begin{proof}
It suffices to show that $u=\RLint{\alpha}\Caputo u$ for $u \in W^{1,1}(0,T)$. Using the semigroup property of the
Riemann--Liouville fractional integral, which is applicable since $u'\in L^1(0,T)$, together with the fundamental theorem of calculus and the assumption $u(0) = 0$, we obtain
\begin{align*}
    \RLint{\alpha}\Caputo u(t) = \RLint{\alpha}\RLint{1-\alpha}u'(t)
    = \RLint{1} u'(t) = \int_0^t u'(s)\,ds = u(t) \qquad \text{ a.e. in } [0,T].
\end{align*}
Since $\Caputo u\in L^2(0,T)$, this proves the proposition.
\end{proof}\noindent
In order to incorporate inhomogeneous initial values, we define the affine trial space
\begin{align*}
 X^\alpha_{u_0}:= u_0 +X^\alpha.
\end{align*}
We consider the following weak formulation of \eqref{eq:frac_diff}: find $u \in X^\alpha_{u_0}$ such that
\begin{align} \label{eq:continuous_PG}
\skp{\Dalpha(u-u_0)- f(\cdot,u)}{v} = 0 \qquad \text{for all } v \in L^2(0,T).
\end{align}
The solution $u$ of \eqref{eq:frac_diff} also solves \eqref{eq:continuous_PG}: by the Volterra representation, $u-u_0 = \RLint{\alpha} f(\cdot,u)$ with $f(\cdot,u) \in C([0,T]) \subset L^2(0,T)$, hence $u \in X^\alpha_{u_0}$ and $\Dalpha(u-u_0) = f(\cdot,u)$. The following theorem shows that this is the only solution of \eqref{eq:continuous_PG}, so that both formulations are equivalent.
\begin{theorem}\label{thm:solvability}
Let $f$ satisfy Assumption~\ref{ass:f}. Then, problem \eqref{eq:continuous_PG} has a unique solution $u\in X^\alpha_{u_0}$.
\end{theorem}
\begin{proof}
The proof is a standard fixed point argument. Write
$u=u_0+\RLint{\alpha} q$ with  $q\in L^2(0,T)$ and define 
$$
\Phi_f(q) :=f(\cdot,u_0+\RLint{\alpha} q).
$$
Then, since $\Dalpha(u-u_0) = q$, \eqref{eq:continuous_PG} is equivalent to finding a fixed point of $\Phi_f$ in $L^2(0,T)$.
Let $q_1,q_2\in L^2(0,T)$. Then, the Lipschitz condition gives
$$
|\Phi_f(q_1)-\Phi_f(q_2)|\le L_1 |\RLint{\alpha}(q_1-q_2)| \leq L_1 \RLint{\alpha}(|q_1-q_2|).
$$
Thus, iterating this inequality $k$-times gives 
$|\Phi_f^k(q_1)-\Phi_f^k(q_2)|
\le L_1^k \RLint{k\alpha}(|q_1-q_2|),
$
which implies
$$
\|\Phi_f^k(q_1)-\Phi_f^k(q_2)\|_{L^2(0,T)}
\le
\frac{L_1^kT^{k\alpha}}{\Gamma(k\alpha+1)}
\|q_1-q_2\|_{L^2(0,T)}.
$$
Since 
$
\sum_{n=0}^\infty \frac{L_1^nT^{n\alpha}}{\Gamma(n\alpha+1)}
=
E_\alpha(L_1T^\alpha)<\infty,
$
where $E_\alpha$ is the Mittag--Leffler function,
we obtain $\frac{L_1^kT^{k\alpha}}{\Gamma(k\alpha+1)} \rightarrow 0$ for $k \rightarrow \infty$, and thus a contraction $\Phi_f^k$ for sufficiently large $k$. 
The Banach fixed-point theorem applied to $\Phi_f^k$ gives a unique fixed point $q$, which is also a fixed point of $\Phi_f$.
\end{proof}

\subsection{Discretization}
In order to keep the notation short, we only consider scalar valued functions in the following, noting that the case of vector valued functions works almost verbatim.
Let $\TT=\{I_i := (a_i,b_i)\;:\; a_i<b_i, i=1,\dots,N\}$ be a partition of $(0,T)$ into intervals, and for $I \in \TT$ define
$h_I=\operatorname{diam}(I)$. 
We define the space of (discontinuous) piecewise polynomials of degree $p \in \mathbb{N}_0$ as
\begin{align*}
 \mathcal{P}^p(\TT):=\{v:\ v|_I\in\mathcal P^p(I)\ \forall I\in\TT\}.
\end{align*}
As subspace of $X^\alpha_{u_0} \times L^2(0,T)$, we take the conforming subspaces
\begin{align*}
 X_\TT^p:=u_0+\RLint{\alpha} \mathcal{P}^p(\TT) \subset X^\alpha_{u_0},\qquad
 Y_\TT^p:=\mathcal{P}^p(\TT) \subset L^2(0,T).
\end{align*}
%By density of piecewise polynomials in $L^2$ and continuity of $\RLint{\alpha}$, we obtain density of the discrete subspace since
%$$
%X^\alpha = \RLint{\alpha}(L^2(0,T)) =  \RLint{\alpha}(\overline{\mathcal{P}^p(\TT)}^{L^2}) \subseteq  \overline{\RLint{\alpha} \mathcal{P}^p(\TT)}^{X^\alpha} \subseteq \overline{X^\alpha}^{X^\alpha}  = X^\alpha.
%$$
The discrete problem then reads as: find $U_\TT=u_0+\RLint{\alpha} q_\TT$ with $q_\TT \in \mathcal{P}^p(\TT)$ such that
\begin{align}
  \bigl(q_{\mathcal T}-f(\cdot,U_{\mathcal T}),v_{\mathcal T}
  \bigr)_{L^2(0,T)} = 0
  \qquad\forall v_{\mathcal T}\in \mathcal{P}^p(\mathcal T).
  \label{eq:nonlinear-discrete}
\end{align}
or, equivalently, find $W_\TT \in \RLint{\alpha} \mathcal{P}^p(\TT)$ such that 
\begin{align*}
  \bigl(\Dalpha W_{\mathcal T}-f(\cdot,u_0+W_{\mathcal T}),
    v_{\mathcal T}\bigr)_{L^2(0,T)} =0
  \qquad\forall v_{\mathcal T}\in \mathcal{P}^p(\mathcal T),
\end{align*}
where $U_{\mathcal T}=u_0+W_{\mathcal T}$.
Unique solvability of the discrete problem holds under a mesh size restriction and is given in the next section.
\begin{example}
The basis functions in the space $\RLint{\alpha} \mathcal P^0(\TT)$ can be explicitly expressed by
\begin{align*}
\varphi_j(t) = \RLint{\alpha}\chi_{(t_{j-1},t_j)} =
\frac1{\Gamma(\alpha+1)}
\begin{cases}
0,
& 0\le t< t_{j-1},
\\[1ex]
(t-t_{j-1})^\alpha,
& t_{j-1}\leq t < t_j,
\\[1ex]
(t-t_{j-1})^\alpha-(t-t_j)^\alpha,
& t\geq t_j.
\end{cases}
\end{align*}
We can interpret these as fractional hat-functions with a non-local tail (see Figure~\ref{fig:basis} for an illustration).

\begin{figure}[ht]
\begin{center}
\begin{tikzpicture} \begin{axis}[ width=10cm, height=6cm, xlabel={$t$}, ylabel={$\varphi_j(t)$}, xmin=0, xmax=1, ymin=0, %grid=both,
legend pos=north west, samples=300, domain=0:1, ] % Parameters: % alpha = 0.6 % Gamma(1.6) ≈ 0.8935153493 
\addplot[ultra thick, blue]
{
    (max(x,0)^0.6 - max(x-0.25,0)^0.6)/0.8935153493
};
\addlegendentry{$\varphi_1$}

\addplot[ultra thick, orange]
{
    (max(x-0.25,0)^0.6 - max(x-0.5,0)^0.6)/0.8935153493
};
\addlegendentry{$\varphi_2$}

\addplot[ultra thick, green!60!black]
{
    (max(x-0.5,0)^0.6 - max(x-0.75,0)^0.6)/0.8935153493
};
\addlegendentry{$\varphi_3$}

\addplot[ultra thick, red]
{
    (max(x-0.75,0)^0.6 - max(x-1,0)^0.6)/0.8935153493
};
\addlegendentry{$\varphi_4$} % Mesh nodes 
\addplot[densely dashed, gray] coordinates {(0,0) (0,0.52)}; \addplot[densely dashed, gray] coordinates {(0.25,0) (0.25,0.52)}; \addplot[densely dashed, gray] coordinates {(0.5,0) (0.5,0.52)}; \addplot[densely dashed, gray] coordinates {(0.75,0) (0.75,0.52)}; \addplot[densely dashed, gray] coordinates {(1,0) (1,0.52)}; 
\end{axis} \end{tikzpicture}
\caption{Basis functions for $\RLint{\alpha}\mathcal{P}^0(\TT)$ for a mesh on $(0,1)$ with 4 elements and $\alpha = 0.6$.}
\label{fig:basis}
\end{center}
\end{figure}
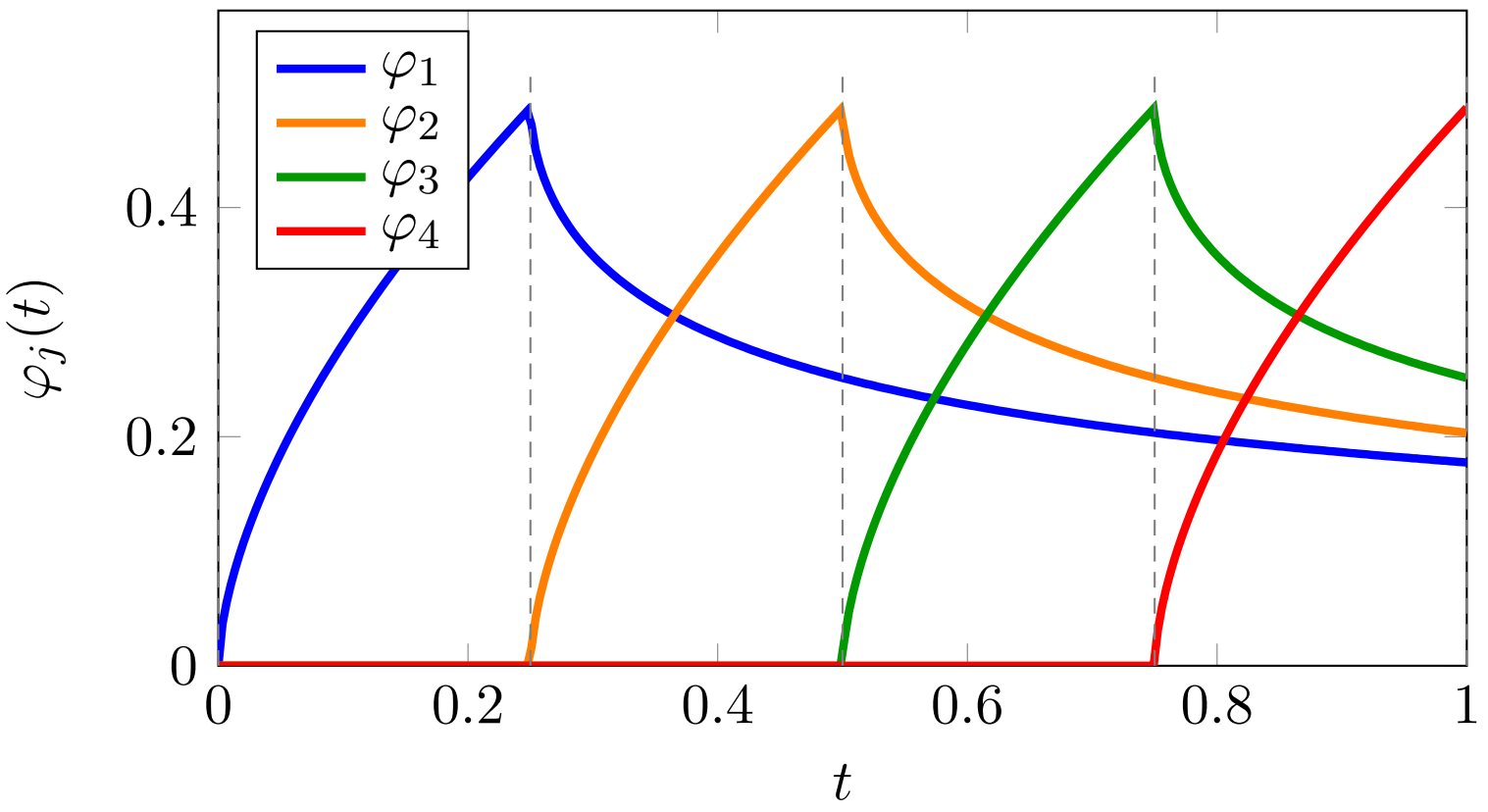
\end{example}

%\begin{proposition}
%Let $\TT$ be a mesh on $[0,T]$ and assume that $f$ satisfies the assumptions above. Let    
%\begin{align}
%  \frac{L_1 h_{\max}^{\alpha}}{\Gamma(1+\alpha)}<1,
%  \qquad
%  h_{\max}:=\max_{I\in\mathcal T}h_I.
%  \label{eq:nonlinear-step-size}
%\end{align}
%Then, \eqref{eq:nonlinear-discrete-fixed-point} has a unique fixed point $q_\TT \in L^2(0,T)$.
%\end{proposition}

%\begin{proof}
%To see this, we solve successively on the intervals $I_i$.
%Suppose that $q_{\mathcal T}$ has already been determined on
%$(0,a_i)$, and define the known history contribution
%\[
%  H_i(t)
%  :=
%  u_0+\frac{1}{\Gamma(\alpha)}
%  \int_0^{a_i}(t-s)^{\alpha-1}q_{\mathcal T}(s)\,ds,
%  \qquad t\in I_i.
%\]
%On the current interval, introduce
%\[
%  (J_{a_i}^{\alpha}r)(t)
%  :=
%  \frac{1}{\Gamma(\alpha)}
%  \int_{a_i}^{t}(t-s)^{\alpha-1}r(s)\,ds.
%\]
%With $\Pi_i$ denoting the $L^2(I_i)$-orthogonal projection onto
%$\mathbb P_p(I_i)$, the local problem is
%\[
%  q_i=\Phi_i(q_i),
%  \qquad
%  \Phi_i(r)
%  :=
%  \Pi_i f\bigl(\cdot,H_i+J_{a_i}^{\alpha}r\bigr),
%  \qquad
%  q_i:=q_{\mathcal T}|_{I_i}.
%\]
%The $L^2$-stability of $\Pi_i$, the Lipschitz continuity of $f$,
%and the stability of fractional integration imply
%$$
%\|\Phi_i(r)-\Phi_i(s)\|_{L^2(I_i)}
%\le L_1\|J_{a_i}^{\alpha}(r-s)\|_{L^2(I_i)}
% \le \frac{L_1h_{I_i}^{\alpha}}{\Gamma(1+\alpha)} \|r-s\|_{L^2(I_i)}.
%$$
%Under \eqref{eq:nonlinear-step-size}, $\Phi_i$ is a contraction.
%The Banach fixed-point theorem therefore gives a unique
%solution on each interval and hence a unique discrete solution
%on $(0,T)$.
%\end{proof}

\subsection{Main result}

The Petrov--Galerkin formulation directly leads to a residual-type a-posteriori error indicator. For that, we define the residual
\begin{align*}
    R_\TT:=q_\TT-f(\cdot, U_\TT).
\end{align*}
Rather than taking the elementwise residual as error indicator, we aim for an estimator weighted with element lengths to obtain error reduction on refined elements there. Thus, as in \cite{FN2025} we consider an elementwise derivative of the residual $(R_\TT|_I)'$.
By Lemma~\ref{lem:weightedL2}, however, this may only be well defined in a weighted $L^2$-setting. 
Thus, for every $I = (t_i,t_{i+1}) \in \TT$, we define $\rho_I(t) = t-t_i$ and introduce for $\beta = \frac{1-\alpha}{2} > 0$ the error indicators
\begin{align}\label{eq:estimator}
 \eta_\TT(I)^2= \eta_\TT(I,U_\TT)^2:=h_I^{2(1-\beta)}
 \norm{\rho_I^\beta R_\TT'}_{L^2(I)}^2,
 \qquad
  \eta_\TT^2= \eta_\TT( U_\TT)^2:=\sum_{I\in\mathcal T}\eta_\TT(I, U_\TT)^2.
\end{align}

The following algorithm realizes the adaptive mesh refinement steered by the a-posteriori error estimator $\eta_\TT$.

\begin{algorithm}[ht]
\caption{Adaptive Algorithm}
\label{alg:adaptive}
\begin{algorithmic}[1]
\Require Initial time mesh $\mathcal T_0$,
         marking parameter $0<\theta<1$.
\For{$\ell=0,1,2,\ldots$}
    \State Compute the Petrov--Galerkin solution
    $U_{\mathcal T_\ell}
    \in X^p_{\TT_\ell}$ to \eqref{eq:nonlinear-discrete} on the mesh $\TT_\ell$.

    \State Compute local error indicators
    $\eta_{\mathcal T_\ell}(I)$
    for all $I\in\mathcal T_\ell$ defined in \eqref{eq:estimator}.

    \State Find a set
    $\mathcal M_\ell\subseteq\mathcal T_\ell$
    of minimal cardinality such that
    \[
        \sum_{I\in\mathcal M_\ell}
        \eta_{\mathcal T_\ell}(I)^2
        \ge \theta
        \sum_{I\in\mathcal T_\ell}
        \eta_{\mathcal T_\ell}(I)^2.
    \]

    \State Initialize
    $\widehat{\mathcal M}_\ell := \mathcal M_\ell$.\label{alg:closure-start}

    \While{there exist $I\in\widehat{\mathcal M}_\ell$ and a neighbor $J\in\mathcal T_\ell\setminus\widehat{\mathcal M}_\ell$ of $I$ with $h_J>h_I$}
        \State $\widehat{\mathcal M}_\ell := \widehat{\mathcal M}_\ell\cup\{J\}$.
    \EndWhile

    \State Bisect all $I\in\widehat{\mathcal M}_\ell$
    to obtain the new mesh $\mathcal T_{\ell+1}$.\label{alg:closure-end}
\EndFor
\end{algorithmic}
\end{algorithm}
The refinement in steps~\ref{alg:closure-start}--\ref{alg:closure-end} is not merely bisection of marked elements. The inverse estimate in Lemma~\ref{lem:weighted-fractional-inverse} requires a comparability condition for neighboring elements. Consequently, we have to do a closure step to guarantee this property across the mesh refinement. The refinement strategy from \cite{AFFKP2013} realizes this exact step, and starting from a uniform mesh $\TT_0$, guarantees that 
\begin{align}\label{eq:comparability}
\frac{1}{2}\le\frac{h_I}{h_J}\leq 2
\end{align}
for all neighboring elements $I,J \in \TT_\ell$ and all meshes $\TT_\ell$ generated by the algorithm. 
Denote by $\mathbb{T}$ the set of all meshes that can be obtained from an initial mesh $\TT_0$ by this mesh refinement strategy. Then, \cite{AFFKP2013} also provides mesh closure and overlay estimates
\begin{align*}
\#\TT_\ell - \#\TT_0 \leq C_{\rm cls} \sum_{j < \ell} \# \mathcal{M}_j, \qquad\qquad \#(\TT \oplus \TT') \leq \#\TT +\#\TT' -\#\TT_0, 
\end{align*}
where $\TT,\TT' \in \mathbb{T}$ and $\TT \oplus \TT'$ denotes their coarsest common refinement. 
\bigskip

The following theorem is the main result of this paper. It states optimal adaptive time stepping for nonlinear Caputo differential equations.

\begin{theorem}\label{thm:optimality}
Let $0<\alpha<1$, $p\in\mathbb N_0$, and $f$ satisfy Assumption~\ref{ass:f}.

Then, for any sufficiently fine uniform initial mesh $\mathcal T_0$, there exists $\theta_\star\in(0,1)$ such that Algorithm~\ref{alg:adaptive} with marking parameter $0<\theta<\theta_\star$ is rate-optimal.
More precisely, for every $s>0$, there exists a constant $C_{\mathrm{opt}}>0$ such that
\begin{align}\label{eq:optimality1}
\sup_{\ell\ge0}
(\#\mathcal T_\ell-\#\mathcal T_0+1)^s
\eta_{\mathcal T_\ell}
\le
C_{\mathrm{opt}}
\sup_{N\ge0}(N+1)^s
\inf_{\substack{
\mathcal T\in\mathbb T\\
\#\mathcal T-\#\mathcal T_0\le N
}}
\eta_{\mathcal T}.
\end{align}
In particular, if the right-hand side is finite, the corresponding Petrov--Galerkin approximations satisfy
\begin{align}\label{eq:optimality2}
\|u-U_{\mathcal T_\ell}\|_{X^\alpha}
\le
C(\#\mathcal T_\ell-\#\mathcal T_0+1)^{-s}
\qquad\text{for all }\ell\ge0.
\end{align}
\end{theorem}

\section{T-monotonicity and boundedness of discrete solutions}
\label{sec:Tmonotonicity}

In this section, we provide essential technical ingredients for the proof of Theorem~\ref{thm:optimality}. In particular, we show $T$-monotonicity with uniform constants over the mesh hierarchy, which also directly gives discrete solvability. Moreover, we provide $L^\infty$-bounds for the discrete solutions $U_\TT$, which will allow the treatment of nonlinear product terms.

\subsection{T-monotonicity}
A key property for our analysis is so called $T$-monotonicity, a weaker version of strong monotonicity of the nonlinear operator, which is formulated in the following proposition for the discrete problem. $T$-monotonicity also directly gives unique solvability for our discrete formulation by \cite{FN2026}.

\begin{proposition}\label{pro:Tmonotonicity}
Define the nonlinear operator $A(u) := \Dalpha (u-u_0) - f(\cdot,u)$.
Let $\TT_0$ be a mesh of $(0,T)$ that satisfies
\begin{align}\label{ass:mesh_fineness}
\frac{L_1 h_{\TT_0,\max}^\alpha}{\Gamma(1+\alpha)} < 1, \quad \text{ with } h_{\TT_0, \max}:=\max_{I \in \TT_0} h_I.
\end{align}
Then there exists a Lipschitz continuous operator $T: X^\alpha_{u_0} \rightarrow L^2(0,T)$ such that, for any conforming refinement $\TT$ of $\TT_0$, there holds $T(X_\TT^p) = Y_\TT^p$ and
\begin{align}
\skp{A(U_\TT)-A(V_\TT)}{T(U_\TT)-T(V_\TT)} \geq C \norm{U_\TT-V_\TT}_{X^\alpha}^2 \qquad \forall U_\TT,V_\TT \in X_\TT^p.
\end{align}
The constant $C>0$ depends only on $\alpha,p,L_1$ and $\TT_0$ and is independent of $\TT$.
\end{proposition}
\begin{proof}
For $w \in X^\alpha_{u_0}$, write $w = u_0 + \RLint{\alpha}q$ with $q = \Dalpha(w-u_0) \in L^2(0,T)$ and define the operator
\begin{align}\label{def:T}
Tw := \omega_0 q = \omega_0  \Dalpha (w-u_0),
\end{align}
where $\omega_0 \in \PP^0(\TT_0)$ is defined elementwise on the coarse mesh as $\omega_0(t) = \gamma^{2(i-1)}$
for $t \in I_{i}$ and $I_{i} \in \TT_0$ with some parameter $\gamma \in (0,1)$ to be chosen later, depending only on $\alpha$, $L_1$ and $\TT_0$. In particular, $T$ does not depend on the refinement $\TT$.
Since $0<\omega_0\leq 1$, the definition of the $X^\alpha$-norm gives $\norm{Tw-Tv}_{L^2(0,T)} \leq \norm{w-v}_{X^\alpha}$ for all $w,v \in X^\alpha_{u_0}$, i.e., $T$ is Lipschitz continuous.
Now fix a conforming refinement $\TT$ of $\TT_0$. Then $\omega_0 \in \mathcal{P}^0(\TT)$ is positive, so multiplication by $\omega_0$ is a bijection of $\mathcal{P}^p(\TT)$ onto itself. Since $X_\TT^p = u_0 + \RLint{\alpha}\mathcal{P}^p(\TT)$, this shows $T(X_\TT^p) = \omega_0\mathcal{P}^p(\TT) = Y_\TT^p$.
We show the result by writing $U_\TT = u_0 + \RLint{\alpha} q_\TT, V_\TT = u_0 + \RLint{\alpha} r_\TT$ with $q_\TT,r_\TT \in \mathcal{P}^p(\TT)$.
T-monotonicity translates to
\begin{align*}
&\skp{q_\TT-r_\TT - f(\cdot,u_0+\RLint{\alpha}q_\TT)+f(\cdot,u_0+\RLint{\alpha}r_\TT)}{\omega_0(q_\TT-r_\TT)} \geq C \norm{q_\TT-r_\TT}_{L^2(0,T)}^2.
\end{align*}
We aim to show this estimate for all $q_\TT,r_\TT \in \mathcal{P}^p(\TT)$.
Denote by 
\begin{align*}
  \norm{v}_{L^2_{\omega_0}}:= \Big(\int_0^T \omega_0 |v|^2 \ dt \Big)^{\frac12},
\end{align*} the $\omega_0$-weighted $L^2$-norm. 
%With $\omega_0 \geq \gamma^{2(N-1)}$, 
Lipschitz continuity of $f$ and Cauchy-Schwarz imply
\begin{align}\label{eq:Tmono1}
&\skp{q_\TT-r_\TT - f(\cdot,u_0+\RLint{\alpha}q_\TT)+f(\cdot,u_0+\RLint{\alpha}r_\TT)}{\omega_0(q_\TT-r_\TT)} \nonumber \\
&\qquad\qquad \geq \norm{q_\TT-r_\TT}_{L^2_{\omega_0}}^2 - L_1\int_0^T |\RLint{\alpha}q_\TT-\RLint{\alpha}r_\TT||q_\TT-r_\TT| \omega_0 \; dt \nonumber \\
&\qquad\qquad \geq \norm{q_\TT-r_\TT}_{L^2_{\omega_0}}^2 - L_1 \norm{q_\TT-r_\TT}_{L^2_{\omega_0}}\norm{\RLint{\alpha}(q_\TT-r_\TT)}_{L^2_{\omega_0}}.
\end{align}
In order to estimate the weighted norm of the Riemann--Liouville fractional integral, write $\TT_0 = \{I_1,\dots,I_{N_0}\}$ with $I_j = (t_{j-1},t_j)$ and $h_j := h_{I_j}$. For $v \in L^2(0,T)$ and a subinterval $I \subseteq (0,T)$, we write
$
\norm{v}_{L^2_{\omega_0}(I)}^2 := \int_I \omega_0 |v|^2 \ dt.
$

For $t\in I_j$, we split the integral in $\RLint{\alpha}v(t)$ at $t_{j-1}$ into a local and a history contribution,
\begin{align*}
\RLint{\alpha} v(t) = J_{t_{j-1}}^{\alpha}v(t) + H_jv(t), \qquad H_jv(t) := \frac{1}{\Gamma(\alpha)}\int_0^{t_{j-1}}(t-s)^{\alpha-1}v(s)\,ds,
\end{align*}
which induces the decomposition $\RLint{\alpha} = D + H$ with $Dv|_{I_j} := J_{t_{j-1}}^{\alpha}v$ and $Hv|_{I_j} := H_jv$.
 On $I_j$, $J_{t_{j-1}}^{\alpha}v$ only depends on $v|_{I_j}$. Hence, the stability estimate \eqref{eq:IalphaL2} on the interval $I_j$ of length $h_j$ gives
\begin{align*}
\norm{D v}_{L^2_{\omega_0}}^2 =
\sum_{j=1}^{N_0}\gamma^{2(j-1)}\norm{J_{t_{j-1}}^{\alpha}v}_{L^2(I_j)}^2 \leq \sum_{j=1}^{N_0}\frac{\gamma^{2(j-1)}h_j^{2\alpha}}{\Gamma(1+\alpha)^2} \norm{v}_{L^2(I_j)}^2 \leq \frac{h_{\TT_0,\max}^{2\alpha}}{\Gamma(1+\alpha)^2}\norm{v}_{L^2_{\omega_0}}^2.
\end{align*}
For the history part, note that $H_jv = \RLint{\alpha}(v\chi_{(0,t_{j-1})})$ on $I_j$, i.e., $H_j v$ is the Riemann--Liouville integral of $v$ extended by zero after $t_{j-1}$. With $C_T := \frac{T^{\alpha}}{\Gamma(1+\alpha)}$, the stability estimate \eqref{eq:IalphaL2} gives
\begin{align*}
\norm{H_j v}_{L^2(I_j)}^2 \leq \norm{\RLint{\alpha}(v\chi_{(0,t_{j-1})})}_{L^2(0,T)}^2 \leq C_T^2\norm{v}_{L^2(0,t_{j-1})}^2 = C_T^2\sum_{i<j}\norm{v}_{L^2(I_i)}^2.
\end{align*}
Multiplying by $\omega_0|_{I_j} = \gamma^{2(j-1)} = \gamma^{2(j-i)}\gamma^{2(i-1)}$ yields
\begin{align*}
\norm{H v}_{L^2_{\omega_0}(I_j)}^2 \leq C_T^2\sum_{i<j}\gamma^{2(j-i)}\,\gamma^{2(i-1)}\norm{v}_{L^2(I_i)}^2 = C_T^2\sum_{i<j}\gamma^{2(j-i)}\norm{v}_{L^2_{\omega_0}(I_i)}^2.
\end{align*}
Summing over $j$, exchanging the order of summation and using $\sum_{j>i}\gamma^{2(j-i)} \leq \sum_{k=1}^\infty\gamma^{2k} = \frac{\gamma^2}{1-\gamma^2}$, we obtain
\begin{align*}
\norm{Hv}_{L^2_{\omega_0}}^2 \leq C_T^2\sum_{i=1}^{N_0}\Big(\sum_{j>i}\gamma^{2(j-i)}\Big)\norm{v}_{L^2_{\omega_0}(I_i)}^2 \leq C_T^2\frac{\gamma^2}{1-\gamma^2}\norm{v}_{L^2_{\omega_0}}^2.
\end{align*}
Using the triangle inequality finally gives  
$$
\norm{\RLint{\alpha}v}_{L^2_{\omega_0}} \leq \norm{D v}_{L^2_{\omega_0}} + \norm{H v}_{L^2_{\omega_0}} \leq \Big(\frac{h_{\TT_0,\max}^\alpha}{\Gamma(1+\alpha)}+C_T\frac{\gamma}{\sqrt{1-\gamma^2}}\Big)\norm{v}_{L^2_{\omega_0}}.
$$
Inserting everything into \eqref{eq:Tmono1}, we obtain 
\begin{align*}
&\skp{q_\TT-r_\TT - f(\cdot,u_0+\RLint{\alpha}q_\TT)+f(\cdot,u_0+\RLint{\alpha}r_\TT)}{\omega_0(q_\TT-r_\TT)} \\
&\qquad\qquad \geq \Big(1-L_1\big(\frac{h_{\TT_0,\max}^\alpha}{\Gamma(1+\alpha)}+C_T\frac{\gamma}{\sqrt{1-\gamma^2}}\big)\Big)\norm{q_\TT-r_\TT}_{L^2_{\omega_0}}^2.
\end{align*}
By choice of $h_{\TT_0,\max}$, we have $1-\frac{L_1h_{\TT_0,\max}^\alpha}{\Gamma(1+\alpha)} =: a > 0$. Consequently, we can choose $\gamma \in (0,1)$ small enough such that $L_1C_T\frac{\gamma}{\sqrt{1-\gamma^2}} \leq \frac{a}{2}$. Together with $\norm{v}_{L^2_{\omega_0}} \geq \gamma^{{N_0}-1}\norm{v}_{L^2(0,T)}$ this shows T-monotonicity with a constant independent of $\TT$.
\end{proof}
\subsection{Boundedness of discrete solutions}
Denoting the $L^2$-orthogonal projection onto $\PP^p(I)$ by $\Pi_I$ for $I \in \TT$ and its elementwise extension to $\PP^p(\TT)$ by $\Pi_{\mathcal T}$, we can write
\eqref{eq:nonlinear-discrete} as the fixed-point equation
\begin{align}
  q_{\mathcal T}
  =
  \Pi_{\mathcal T}
  f\bigl(\cdot,u_0+J_0^\alpha q_{\mathcal T}\bigr).
  \label{eq:nonlinear-discrete-fixed-point}
\end{align}
The following lemma provides uniform $L^\infty$ bounds for the discrete solutions.
\begin{lemma}
\label{lem:uniform-discrete-bound}
Let $0<\alpha<1$, $p \in \mathbb{N}_0$ and let $f$ satisfy Assumption~\ref{ass:f}.
Let the mesh $\TT_0$ satisfy \eqref{ass:mesh_fineness}.
Then, there exists a constant $B>0$, such that for every conforming refinement $\TT$ of $\TT_0$ and every discrete solution $ U_\TT=u_0+\RLint{\alpha} q_\TT \in X^p_\TT$ with $q_\TT\in\mathcal{P}^p(\TT)$, there holds 
\begin{align}
    \norm{q_\TT}_{L^\infty(0,T)} + \norm{U_\TT}_{L^\infty(0,T)}
    + \norm{U_\TT-u_0}_{X^\alpha}
    \leq B.
\end{align}
The constant depends only on $\alpha,p,L_1,T,u_0, \TT_0$ and
$\norm{f(\cdot,u_0)}_{L^\infty(0,T)}$, and is independent
of the mesh $\TT$.
\end{lemma}
\begin{proof}
The proof is split into multiple steps. For given $\delta >0$, we decompose all elements into a set of small elements $\TT^{\leq\delta}:= \{I \in \TT \;:\; h_I \leq \delta\}$ and larger elements $\TT^{>\delta}:=\TT\backslash \TT^{\leq\delta}$. Correspondingly, we write $q_\TT := \chi_{\TT^{\leq\delta}} q_\TT + \chi_{\TT^{>\delta}} q_\TT =: q_\TT^S +q_\TT^L$.

\emph{Step 1: uniform $L^2$-bound for $q_\TT$.}
Continuity of $f$ implies $M:=\norm{f(\cdot,u_0)}_{L^\infty(0,T)} < \infty$.
We use the piecewise constant weight $\omega_0$ from \eqref{def:T} with $\gamma$ as in Proposition~\ref{pro:Tmonotonicity}. This gives, uniformly over all refinements of $\TT_0$ that
$$
\|J_0^\alpha v\|_{L^2_{\omega_0}}
\le C_J\|v\|_{L^2_{\omega_0}}
\qquad \text{ where } L_1C_J<1.
$$
Testing the discrete equation \eqref{eq:nonlinear-discrete-fixed-point} with $\omega_0q_{\mathcal T}$ therefore yields
\begin{align*}
 \norm{q_{\TT}}_{L^2_{\omega_0}}^2
 &=\int_0^T f(t,u_0+\RLint{\alpha} q_{\TT}(t))\cdot q_{\TT}(t)
                                  \omega_0(t)\,dt\\
 &\le\left(
      \norm{f(\cdot,u_0)}_{L^2_{\omega_0}}
      +L_1\norm{\RLint{\alpha} q_{\TT}}_{L^2_{\omega_0}}
       \right)\norm{q_{\TT}}_{L^2_{\omega_0}}
 \le M\sqrt T\norm{q_{\TT}}_{L^2_{\omega_0}}
          +L_1C_J\norm{q_{\TT}}_{L^2_{\omega_0}}^2
\end{align*}
and absorbing the last term into the left-hand side gives the uniform bound $\|q_{\mathcal T}\|_{L^2(0,T)}\le C$ with a constant $C>0$ independent of the refinement level. 

\emph{Step 2: elementwise $L^\infty$-stability of the projection.}
Fix $I \in \TT$ and denote by $\xi_j \in I$ and $h_I w_j$, $j=1,\dots,p+1$, the nodes and weights of the $(p+1)$-point Gau\ss--Legendre quadrature on $I$, where $w_j>0$ are the weights on the reference interval $(0,1)$. Let $\ell_j \in \mathcal{P}^p(I)$ be the corresponding Lagrange polynomials, i.e., $\ell_j(\xi_k) = \delta_{jk}$. Since $\ell_j \in \mathcal{P}^p(I)$, the definition of the elementwise $L^2$-projection $\Pi_I$ and the exactness of the quadrature for the polynomial $\ell_j\,\Pi_I g$ of degree $2p$ give for $g \in L^\infty(I)$
\begin{align*}
\int_I g(t)\ell_j(t)\,dt = \int_I(\Pi_I g)(t)\ell_j(t)\,dt = h_I\sum_{k=1}^{p+1} w_k\,\ell_j(\xi_k)(\Pi_I g)(\xi_k) = h_I w_j(\Pi_I g)(\xi_j).
\end{align*}
Hence, the nodal values of $\Pi_I g$ are bounded by
\begin{align*}
|(\Pi_I g)(\xi_j)| = \frac{1}{h_I w_j}\Big|\int_I g(t)\ell_j(t)\,dt\Big| \leq \frac{\norm{\ell_j}_{L^\infty(I)}}{w_j}\norm{g}_{L^\infty(I)}.
\end{align*}
Since $\Pi_I g \in \mathcal{P}^p(I)$ is determined by its nodal values, i.e., $\Pi_I g = \sum_{j=1}^{p+1}(\Pi_I g)(\xi_j)\,\ell_j$, we conclude
\begin{align*}
\norm{\Pi_I g}_{L^\infty(I)} \leq \sum_{j=1}^{p+1}|(\Pi_I g)(\xi_j)|\,\norm{\ell_j}_{L^\infty(I)} \leq C_p\norm{g}_{L^\infty(I)}.
\end{align*}
By an affine transformation to the reference interval, $\norm{\ell_j}_{L^\infty(I)}$ does not depend on $I$, and thus $C_p$ depends only on $p$.
For $\sigma>0$, introduce another weighted norm
$
    \norm{g}_{\infty,\sigma}
    :=\operatorname*{ess\,sup}_{0<t<T}
       e^{-\sigma t}|g(t)|.
$
For $I = (a,b)$, we have elementwise stability in the weighted norm
$$
    \norm{e^{-\sigma \cdot}\Pi_I g}_{L^\infty(I)}
    \le C_p e^{-\sigma a}\norm{g}_{L^\infty(I)}  \le C_p e^{\sigma h_I}\norm{e^{-\sigma \cdot} g}_{L^\infty(I)}.
$$
\emph{Step 3: Stability of the fractional integral.}
For $g \in L^\infty(0,T)$ and $0<t<T$, we have
\begin{align*}
    e^{-\sigma t}|\RLint{\alpha} g(t)|
    &\le
    \frac{\norm{g}_{\infty,\sigma}}{\Gamma(\alpha)}
    \int_0^t (t-s)^{\alpha-1}
                 e^{-\sigma(t-s)}\,ds
    \le \sigma^{-\alpha}\norm{g}_{\infty,\sigma},
\end{align*}
where the second inequality follows by the definition of $\Gamma$.
Thus, we obtain stability in the weighted norm
\begin{equation}
\label{eq:weighted-fractional-integral-bound}
    \norm{\RLint{\alpha} g}_{\infty,\sigma}
    \le \sigma^{-\alpha}\norm{g}_{\infty,\sigma}.
\end{equation}
In the unweighted norm, Young's convolution inequality directly gives
\begin{align*}
    \norm{\RLint{\alpha} g}_{L^\infty(0,T)}
    \le \frac{T^\alpha}{\Gamma(1+\alpha)} \norm{g}_{L^\infty(0,T)}.
\end{align*}
\emph{Step 4: Control of large element contributions.}
For elements $I \in \TT^{>\delta}$, we employ the polynomial inverse estimate together with the established uniform $L^2$-bound to obtain  
$$
\|q_{\mathcal T}^L\|_{L^\infty(I)} = \|q_{\mathcal T}\|_{L^\infty(I)}
\le C_{\mathrm{inv},p}h_I^{-1/2}
\|q_{\mathcal T}\|_{L^2(I)} \leq CC_{\mathrm{inv},p}\delta^{-1/2} 
$$
and consequently by step~3
$$
\|J_0^\alpha (q_\TT^L)\|_{L^\infty}
\leq \frac{T^\alpha}
{\Gamma(1+\alpha)}CC_{\mathrm{inv},p}\delta^{-1/2} =:K.
$$
\emph{Step 5: Control of small element contributions.}
We choose 
$\sigma:=\max\{1,(4C_pL_1)^{1/\alpha}\}$
and $\delta:=(\log 2)/\sigma$, which implies 
$$
    e^{\sigma \delta}\le2,
    \qquad
    2C_pL_1\sigma^{-\alpha}\le\frac12.
$$
Since $e^{-\sigma t}\leq 1$, Step~4 also bounds the large element contribution in the weighted norm, i.e.,
$\norm{\RLint{\alpha}q_\TT^L}_{\infty,\sigma} \leq \norm{\RLint{\alpha}q_\TT^L}_{L^\infty(0,T)} \leq K$.
Using Lipschitz continuity as in step~1, step~2, the triangle inequality for $\RLint{\alpha}q_\TT = \RLint{\alpha}q_\TT^L + \RLint{\alpha}q_\TT^S$ and \eqref{eq:weighted-fractional-integral-bound}, we obtain
\begin{align*}
 \norm{q_\TT^S}_{\infty,\sigma}
 &\le C_pe^{\sigma\delta}
     \norm{f(\cdot,u_0+\RLint{\alpha}q_\TT)}
                 _{\infty,\sigma}
   \leq 2 C_p(M+L_1
     \norm{\RLint{\alpha}q_\TT}_{\infty,\sigma})             
                 \\
 &\le 2C_p\bigl(M+L_1K + L_1\norm{\RLint{\alpha} q_\TT^S}_{\infty,\sigma}\bigr)
 \le 2C_p(M+L_1K)+2C_pL_1\sigma^{-\alpha}\norm{q_{\TT}^S}_{\infty,\sigma}\\
 &\le 2C_p(M+L_1K)+\tfrac12\norm{q_{\TT}^S}_{\infty,\sigma}.
\end{align*}
Absorbing the last term in the left-hand side gives the uniform bound $\norm{q_\TT^S}_{\infty,\sigma} \leq 4C_p(M+L_1K)$. Since $q_\TT^S$ and $q_\TT^L$ have disjoint supports, this, $\norm{q_\TT^S}_{L^\infty(0,T)} \leq e^{\sigma T}\norm{q_\TT^S}_{\infty,\sigma}$ and Step~4 give
\begin{align*}
\norm{q_\TT}_{L^\infty(0,T)} \leq \norm{q_\TT^S}_{L^\infty(0,T)} + \norm{q_\TT^L}_{L^\infty(0,T)} \leq 4C_p(M+L_1K)\,e^{\sigma T} + CC_{\mathrm{inv},p}\delta^{-1/2}.
\end{align*}
Step~3 and the definition of the $X^\alpha$-norm directly give the bounds for $U_\TT$ as well.
\end{proof}

\section{Reliability and weighted inverse estimates}
\label{sec:reliability}

In the following section, we show that our weighted residual a-posteriori error estimator is an upper bound for the error. Moreover, we derive inverse estimates in weighted norms for the Riemann--Liouville fractional derivative, which will be used in the proof of stability of the estimator on unrefined elements, but may be of independent interest.
\bigskip

\subsection{Reliability of the error estimator}
Let $u$ be the solution of \eqref{eq:continuous_PG} with $q:=\partial_t^\alpha (u-u_0)$ and $U_\TT$ its discrete approximation. Recall the definition of the residual $R_\TT:=q_\TT-f(\cdot, U_\TT)$.
We have that $R_\TT = q_\TT-q + f(\cdot, u) - f(\cdot, U_\TT)$ and thus Lipschitz continuity gives
\begin{align*}
|q-q_\TT|\leq |R_\TT| + |f(\cdot ,u) - f(\cdot ,U_\TT)| 
& \leq |R_\TT| + L_1\RLint{\alpha}|q-q_\TT|.
\end{align*}
Consequently, as in the proof of Theorem~\ref{thm:solvability}, we can iterate this estimate to obtain
\begin{align*}
|q-q_\TT|\leq \sum_{j=0}^{m-1} L_1^j \RLint{j\alpha}|R_\TT| + L_1^m\RLint{m\alpha}|q-q_\TT|.
\end{align*}
Taking $L^2$-norms using the stability estimate \eqref{eq:IalphaL2} and using that $\frac{L_1^mT^{m\alpha}}{\Gamma(1+m\alpha)} \rightarrow 0$ for $m \rightarrow \infty$, we obtain 
\begin{align}\label{eq:residual_bounds_error}
\norm{u-U_\TT}_{X^\alpha} = \norm{q-q_\TT}_{L^2(0,T)} \leq  \sum_{j=0}^\infty\frac{L_1^jT^{j\alpha}}{\Gamma(1+j\alpha)}\norm{R_\TT}_{L^2(0,T)} = E_\alpha(L_1T^\alpha)\norm{R_\TT}_{L^2(0,T)}.
\end{align}
Rather than taking the elementwise residual as error indicator, we aim for an estimator weighted with element lengths to obtain error reduction on refined elements there. Thus, as in \cite{FN2025} we consider an elementwise derivative of the residual $(R_\TT|_I)'$. The caveat here is that, while this is well-defined a.e. for sufficiently smooth $f$, this is not necessarily an $L^2(I)$-function as the Riemann--Liouville derivative that appears when differentiating $f(\cdot,U_\TT)$ may blow up on the left boundary of $I$. In order to compensate for this, we use the weighted approach as in \cite{FMP2021}.

\begin{lemma}\label{lem:weightedL2}
Let $f$ satisfy Assumption~\ref{ass:f}, let $I = (t_{i},t_{i+1}) \in \TT$ be fixed and define $\rho_I(t) := t-t_{i}$ for $t \in I$. Let $q_\TT \in \mathcal{P}^p(\TT)$, $U_\TT := u_0 + \RLint{\alpha}q_\TT$ and $R_\TT := q_\TT - f(\cdot,U_\TT)$.
Then, for $\beta \geq 0$ such that $\alpha+\beta > 1/2$, the following holds:
\begin{enumerate}[label=(\roman*)]
\item $U_\TT \in W^{1,1}(0,T)$ with $U_\TT' = \RLder q_\TT$ almost everywhere, and $R_\TT|_I \in W^{1,1}(I)$ with
\begin{align}\label{eq:nonlinear-residual-derivative}
  R_{\mathcal T}'
  =
  q_{\mathcal T}'
  -(\partial_t f)(\cdot,U_{\mathcal T})
  -\partial_u f(\cdot,U_{\mathcal T})\,\RLder q_{\mathcal T}
  \qquad \text{a.e. in } I,
\end{align}
where $\partial_t f$ and $\partial_u f$ denote the partial derivatives of $f$ with respect to the first and second argument.
\item $\rho_I^\beta \,\big(\RLder q_{\TT}\big)\big|_I \in L^2(I)$. In general, the condition $\alpha+\beta > 1/2$ is sharp.
\item $\rho_I^\beta R_\TT'\big|_I \in L^2(I)$.
\end{enumerate}
\end{lemma}

\begin{proof}
For almost every $t\in(0,T)$, and with the elementwise broken derivative $q_{\TT,\mathrm{br}}'$, the piecewise-polynomial function
$q_{\TT}$ admits the representation
\begin{align}\label{eq:piecewise-poly-representation}
    q_{\TT}(t) &= q_{\TT}(0) + \int_0^t q_{\TT,\mathrm{br}}'(s) ds
    + \sum_{t_j<t}[q_{\TT}]_{t_j}, 
    %\\
    %&= q_{\TT}(0) + \RLint{1} q_{\TT,\mathrm{br}}'(t) + \sum_{j=1}^N[q_{\TT}]_{t_j}\chi_{(t_j,T)}(t).
\end{align}
where $[q_{\TT}]_{t_j} := q_\TT(t_j^+)-q_\TT(t_j^-)$. 
Consequently, we obtain
\begin{align} \label{eq:Ialpha-piecewise-poly}
    \RLint{\alpha}q_{\TT}(t) 
    =\frac{q_{\TT}(0)}{\Gamma(\alpha+1)}t^\alpha
    +\RLint{\alpha+1}q_{\TT,\mathrm{br}}'(t)
    +\frac{1}{\Gamma(\alpha+1)}\sum_{t_j<t}[q_{\TT}]_{t_j}(t-t_j)^\alpha.
\end{align}
Differentiating for almost every $t\notin\{t_1,\ldots,t_{N-1}\}$ yields
\begin{align}\label{eq:RLalpha-piecewise-poly}
\RLder q_{\TT}(t) = \frac{q_{\TT}(0)}{\Gamma(\alpha)}t^{\alpha-1}
    +\RLint{\alpha}q_{\TT,\mathrm{br}}'(t)
    +\frac{1}{\Gamma(\alpha)}\sum_{t_j<t}[q_{\TT}]_{t_j}(t-t_j)^{\alpha-1}.
\end{align}

\emph{Proof of (i).}
By \eqref{eq:Ialpha-piecewise-poly}, $\RLint{\alpha}q_\TT$ consists of the powers $t^\alpha$, $(t-t_j)^\alpha$ and of $\RLint{1}\RLint{\alpha}q_{\TT,\mathrm{br}}'$, which are all absolutely continuous on $[0,T]$. Hence $U_\TT \in W^{1,1}(0,T)$ with $U_\TT' = \RLder q_\TT$ by \eqref{eq:RLalpha-piecewise-poly}. Since $f$ is continuously differentiable by item 3 of Assumption~\ref{ass:f}, the chain rule gives \eqref{eq:nonlinear-residual-derivative}.

\emph{Proof of (ii).}
From \eqref{eq:RLalpha-piecewise-poly}, we observe that restricted to $I = (t_i,t_{i+1}) \in \TT$, $\RLder q_{\TT}(t)$ has a singularity at the left-endpoint of $I$. In other words, we can write 
\begin{align}\label{eq:form_RL}
\RLder q_{\TT}(t) = c (t-t_i)^{\alpha-1} + H_i^{\rm RL}(t) \qquad \text{ for } t \in (t_i,t_{i+1}).
\end{align}
We now claim $H_i^{\rm RL} \in L^\infty(I)$. In the following, we only discuss the case $i\geq 1$, the case of the first interval follows with exactly identical arguments.
We have
\begin{align*}
    H_i^{\rm RL}(t):= \frac{q_{\TT}(0)}{\Gamma(\alpha)}t^{\alpha-1}
        + \RLint{\alpha}q_{\TT,\mathrm{br}}'(t)
        + \frac{1}{\Gamma(\alpha)}\sum_{j=1}^{i-1}[q_{\TT}]_{t_j}(t-t_j)^{\alpha-1}.
\end{align*}
The first term is bounded because due to $i > 1$ the function $t^{\alpha-1}$ is bounded on $(t_i,t_{i+1})$. The same holds for all functions $(t-t_j)^{\alpha-1}$ in the sum. For the second term, we use 
$q_{\TT,\mathrm{br}}'\in L^\infty(0,T)$ and
$$
\left|\RLint{\alpha}q_{\TT,\mathrm{br}}'(t)\right|
\leq \frac{T^\alpha}{\Gamma(\alpha+1)}\norm{q_{\TT,\mathrm{br}}'}_{L^\infty(0,T)}.
$$
Consequently, the assumption $\beta \geq 0$ implies $\rho_I^\beta H_i^{\rm RL} \in L^2(I)$.

For the remaining term in \eqref{eq:form_RL}, we observe that on $I$ there holds $t-t_i =\rho_I$. Thus, the first term is in $L^2$, if and only if
$$
\infty >\int_I \rho_I^{2(\alpha+\beta -1)}(t)dt = \int_0^{h_I} r^{2(\alpha+\beta -1)} dr
$$
and this integral is finite, if and only if $2(\alpha+\beta -1) > -1$, which translates to $\alpha+\beta >1/2$.
This shows (ii).

\emph{Proof of (iii).}
Since $U_\TT$ is continuous, $(\partial_t f)(\cdot,U_\TT)$ is bounded, and item 2 of Assumption~\ref{ass:f} gives $|\partial_u f| \leq L_1$. Thus, \eqref{eq:nonlinear-residual-derivative}, (ii) and $\beta\geq 0$ show $\rho_I^\beta R_\TT' \in L^2(I)$.
\end{proof}\noindent
In order to obtain a reliable estimator that is based on a weighted derivative of the residual in $L^2$, we need to 
use a weighted Poincar\'e inequality. 
For that, the Petrov--Galerkin setting directly gives an elementwise zero mean condition by testing \eqref{eq:nonlinear-discrete} with $v_\TT = \chi_I$, i.e., 
\begin{align}\label{eq:mean-zero}
 \int_I R_\TT(t)\,dt=0.
\end{align}

\begin{lemma}[Weighted Poincar\'e]\label{lem:poincare}
Let $I=(a,b)$, $h=b-a$, $0\le\beta<1/2$, and let $v$ be absolutely
continuous on $I$ with $\rho^\beta v'\in L^2(I)$, $\rho(t)=t-a$, and
$\int_Iv=0$. Then,
\begin{align}\label{eq:poincare}
 \norm v_{L^2(I)}
 \le\frac{h^{1-\beta}}{\sqrt{1-2\beta}}
 \norm{\rho^\beta v'}_{L^2(I)}.
\end{align}
\end{lemma}

\begin{proof}
For fixed $t\in I$, the zero mean assumption gives
\begin{align*}
 v(t)=\frac1h\int_I(v(t)-v(s))\,ds.
\end{align*}
For arbitrary $s,t\in I$, the fundamental theorem of calculus implies together with Cauchy-Schwarz
\begin{align*}
 |v(t)-v(s)|
 &\le\int_{\min(s,t)}^{\max(s,t)}|v'(r)|\,dr
 \leq
 \left(\int_{\min(s,t)}^{\max(s,t)}\rho(r)^{-2\beta}\,dr\right)^{1/2}
 \norm{\rho^\beta v'}_{L^2(I)} \\
 &\leq
 \left(\int_{0}^{h}r^{-2\beta}\,dr\right)^{1/2}
 \norm{\rho^\beta v'}_{L^2(I)}
 = \frac{h^{1/2-\beta}}{\sqrt{1-2\beta}}\norm{\rho^\beta v'}_{L^2(I)},
\end{align*}
which holds since $\beta <1/2$.
Inserting this above leads to
\begin{align*}
 |v(t)|\le
 \frac{h^{1/2-\beta}}{\sqrt{1-2\beta}}
 \norm{\rho^\beta v'}_{L^2(I)}.
\end{align*}
Taking the $L^2(I)$-norm in $t$ gives another $h^{1/2}$ and thus proves the lemma.
\end{proof}

With these ingredients at hand, we show that the weighted estimator is well defined and reliable: combining the residual bound \eqref{eq:residual_bounds_error} with the weighted Poincar\'e inequality and the mean-zero property \eqref{eq:mean-zero}, it controls the error up to a constant that is independent of the mesh.

\begin{lemma}
\label{lem:reliability}
Let $0<\alpha<1$ and let $0\leq \beta < \frac{1}{2}$ satisfy $\alpha+\beta>\frac 12$.
Let $f$ satisfy Assumption~\ref{ass:f}, let $u\in X^\alpha_{u_0}$ solve \eqref{eq:continuous_PG} and $U_\TT \in X^p_\TT$ solve \eqref{eq:nonlinear-discrete}.
Then, the estimator $\eta_\TT(U_\TT)$ is finite and, with the Mittag--Leffler function $E_\alpha$, we have
\begin{equation}
  \|u-U_{\mathcal T}\|_{X^\alpha}
  \le
  \frac{E_\alpha(L_1T^\alpha)}{\sqrt{1-2\beta}}\,
  \eta_{\mathcal T}(U_{\mathcal T}).
  \label{eq:nonlinear-reliability}
\end{equation}
\end{lemma}

\begin{proof}
By Lemma~\ref{lem:weightedL2}~(i) and (iii), we have $R_\TT|_I \in W^{1,1}(I)$ and $\rho_I^\beta R_\TT' \in L^2(I)$ for every $I \in \TT$. Hence every local indicator, and therefore the global estimator, is finite.
Moreover, $R_\TT$ has zero mean on every element by \eqref{eq:mean-zero}. Thus, the weighted Poincar\'e inequality of Lemma~\ref{lem:poincare} applies on each $I \in \TT$ and gives
\begin{align*}
  \norm{R_\TT}_{L^2(I)}^2
  \leq
  \frac{h_I^{2(1-\beta)}}{1-2\beta}
  \norm{\rho_I^\beta R_\TT'}_{L^2(I)}^2
  =
  \frac{\eta_\TT(I,U_\TT)^2}{1-2\beta}.
\end{align*}
Summing over all $I \in \TT$ yields $\norm{R_\TT}_{L^2(0,T)} \leq (1-2\beta)^{-1/2}\,\eta_\TT(U_\TT)$, and inserting this into the residual bound \eqref{eq:residual_bounds_error} proves \eqref{eq:nonlinear-reliability}.
\end{proof}

\subsection{Weighted inverse estimates}
A key to our optimality proof is the application of inverse estimates for the Caputo operator. 
For this, we have to assume that neighboring elements have comparable sizes, i.e., for $I \in \TT$, we denote by $I^-\in\TT$ its predecessor element in the mesh (assuming $I$ is not the first mesh element), and assume that there is a fixed constant $\kappa\geq 1$ such that
\begin{align}    \label{eq:local-mesh-ratio}
    \kappa^{-1}\leq\frac{h_{I^-}}{h_I} \leq\kappa.
\end{align}

\begin{lemma}[Weighted fractional inverse estimate]\label{lem:weighted-fractional-inverse}
Let $0\leq\beta< 1/2$ satisfy $1/2 < \alpha+\beta$. Assume that the mesh $\TT$ satisfies \eqref{eq:local-mesh-ratio}. Then,
\begin{align}\label{eq:FI}
\sum_{I\in\TT}h_I^{2(1-\alpha-\beta)}\norm{\rho_I^\beta\RLder v_\TT}_{L^2(I)}^2
 \leq C_{\rm FI}\norm{v_\TT}_{L^2(0,T)}^2
 \qquad \text{ for all } v_\TT\in \mathcal{P}^p(\TT),
\end{align}
where the constant $C_{\rm FI}>0$ depends only on $\alpha, \beta, p, T$ and $\kappa$.
\end{lemma}
\begin{proof}
Fix  an interval $I \in \TT$ and denote its predecessor interval by $I^-$. 

\emph{Step 1: Near-field/far-field splitting.}
We split a function $v_\TT \in \mathcal{P}^p(\TT)$ into a part localized to $I\cup I^-$ and its remainder
\begin{align}
v_\TT = v_\TT \chi_{I\cup I^-} + v_\TT(1-\chi_{I\cup I^-}) =: v_I^\mathrm{near} + v_I^\mathrm{far} 
\end{align}
and call this a splitting into \emph{near-field} and \emph{far-field}.
Both contributions will be estimated separately.

\emph{Step 2: Near-field estimate.}
We prove the estimate
\begin{align}\label{eq:near-local-estimate}
    h_I^{1-\alpha-\beta}\norm{\rho_I^\beta \RLder v_I^{\mathrm{near}}}_{L^2(I)}
    \lesssim \|v_\TT\|_{L^2(I^-\cup I)},
\end{align}
Write $I=(a,a+h)$, $I^- = (a-h_{I^-},a)$.
Formula \eqref{eq:RLalpha-piecewise-poly} implies for $t \in I$ that
\begin{align}\label{eq:RL_representation}
\RLder v_I^{\mathrm{near}}(t) &= \frac{1}{\Gamma(\alpha)}\int_a^t (t-s)^{\alpha-1} v_\TT|_I'(s) ds + \frac{1}{\Gamma(\alpha)}\int_{I^-}(t-s)^{\alpha-1}v_\TT|_{I^-}'(s) ds \nonumber \\
&\quad+
    \frac{1}{\Gamma(\alpha)}v_{\TT}|_{I^-}(a-h_{I^-})(t-a+h_{I^-})^{\alpha-1}
    +\frac{1}{\Gamma(\alpha)}[v_{\TT}]_{a}(t-a)^{\alpha-1}.
\end{align}
%The fundamental theorem of calculus implies
%\begin{align}\label{eq:RL_representation}
% \frac d{dx}\RLint{\alpha} \tilde v(x)
% =\frac{v(0)}{\Gamma(\alpha)}x^{\alpha-1}
%   +\RLint{\alpha} \tilde v'(x).
%\end{align}
%For better readability, we translate $a$ to zero and define for $x \in (0,h_I)$ the function $\tilde v(x)=v_\TT(a+x)$. 
We abbreviate $v_- :=v_{\TT}|_{I^-}$, $v_+ :=v_{\TT}|_{I}$.
For the last term in \eqref{eq:RL_representation}, using the mesh comparability condition together with a standard polynomial inverse inequality, we obtain 
\begin{align*}
 h_I^{2(1-\alpha-\beta)}
 &\norm{(t-a)^{\beta+\alpha-1} [v_{\TT}]_{a}}_{L^2(I)}^2 
 \lesssim h_I|[v_{\TT}]_{a}|^2 
 %\lesssim h_I(|v_-(a)|^2 + |v_+(a)|^2) \\
% &\lesssim  
% \int_{I^-}|v_-(a)|^2 dx +  \int_I|v_+(a)|^2 dx  \\
% &\lesssim \int_{I^-}|v_-(x)|^2 dx + \int_{I^-}\left(\int_x^a v_- '(y) dy\right)^2 dx 
% +\int_I|v_+(x)|^2 dx + \int_I\left(\int_a^x v_+ '(y) dy\right)^2 dx \\
%  &\leq \norm{v_\TT}_{L^2(I \cup I^-)}^2 +  h_{I^-}^2 \norm{v_-'}_{L^2(I^-)}^2+  h_I^2 \norm{v_+'}_{L^2(I)}^2
 \lesssim\norm{v_\TT}_{L^2(I \cup I^-)}^2  .
\end{align*}

The third term in \eqref{eq:RL_representation} can be treated with an almost identical argument noting that $(t-a + h_{I^-})^{\alpha -1} \leq h_{I^-}^{\alpha-1} \simeq h_I^{\alpha-1}$ for $t \in I$.

For the first term in \eqref{eq:RL_representation}, a shifted variant of inequality
\eqref{eq:IalphaL2} and an inverse estimate give
\begin{align*}
 h_I^{1-\alpha-\beta}\norm{\rho_I^\beta J_a^\alpha v_+'}_{L^2(I)}
 \leq h_I^{1-\alpha}\norm{J_a^\alpha(v_+')}_{L^2(I)}
 \lesssim h_I\norm{v_+'}_{L^2(I)}
 \lesssim \norm{v}_{L^2(I)}.
\end{align*}
Finally, for the second term in \eqref{eq:RL_representation}, we set $g(t):= \int_{I^-}(t-s)^{\alpha-1}v_-'(s) ds$ and estimate
with Young's convolution inequality and an inverse inequality
\begin{align*}
 h_I^{1-\alpha-\beta}
 &\norm{\rho_I^{\beta} g}_{L^2(I)} \leq  h_I^{1-\alpha}\norm{g}_{L^2(I)} \lesssim h_I^{1-\alpha}(h_I+h_{I^-})^\alpha\norm{v_-'}_{L^2(I^-)}
 \lesssim \norm{v_\TT}_{L^2(I^-)}.
\end{align*}

Combining all estimates shows \eqref{eq:near-local-estimate}. Summation over $I$ and noting that the $L^2$-norms on the right-hand side have fixed finite overlap, we obtain
\begin{align*}
   \sum_I h_I^{2(1-\alpha-\beta)}\norm{\rho_I^\beta \RLder v_I^{\mathrm{near}}}_{L^2(I)}^2
    \lesssim \|v_\TT\|_{L^2(0,T)}^2.
\end{align*}

\emph{Step 3: Far field estimate.}
We want to show
\begin{align}\label{eq:far-estimate}
 \sum_I h_I^{2(1-\alpha-\beta)}\norm{\rho_I^\beta\RLder v_I^{\rm far}}_{L^2(I)}^2
 \lesssim\norm{v_\TT}_{L^2(0,T)}^2.
\end{align}
For $t \in I$, due to the support properties of the far-field, we may interchange derivative and Riemann--Liouville fractional integral to obtain the representation
\begin{align*}
 \RLder v_I^{\rm far}(t) = \frac{d}{dt} \RLint{\alpha} v_I^{\rm far}(t)
 =\frac{\alpha-1}{\Gamma(\alpha)}\int_{0}^{a-h_{I^-}}
 (t-s)^{\alpha-2}v_\TT(s)\,ds.
\end{align*}
We note that for $t \in I$, there holds $t-s\geq h_{I^-} \simeq h_I$ for all $s \in (0,a-h_{I^-})$.
For fixed $t\in I$, we now split $(0,a-h_{I^-})$ into dyadic annuli
\begin{align*}
 A_k(t)=\{s:2^k\kappa^{-1}h_I\le t-s<2^{k+1}\kappa^{-1}h_I\} \cap (0,a-h_{I^-}).
\end{align*}
Then, there holds
\begin{align*}
|\RLder v_I^{\rm far}(t)|&\lesssim \sum_{k=0}^\infty \big|\int_{A_k(t)}(t-s)^{\alpha-2}v_\TT(s) ds\big| 
\lesssim \sum_{k=0}^\infty (2^k h_I)^{\alpha-2} \int_{A_k(t)}|v_\TT(s)|\,ds. 
\end{align*}
Introducing the one-sided Hardy--Littlewood maximal operator 
\begin{align*}
 M^-z(t):=\sup_{r>0}\frac1r\int_{(t-r)_+}^t|z(s)|\,ds,
\end{align*}
we estimate 
\begin{align*}
\sum_{k=0}^\infty (2^k h_I)^{\alpha-2} \int_{A_k(t)}|v_\TT(s)|\,ds \leq 
h_I^{\alpha-1} M^- v_\TT(t) 2\sum_{k=0}^\infty 2^{k(\alpha -1)}
\lesssim h_I^{\alpha-1} M^- v_\TT(t).
\end{align*}
Consequently, we obtain 
\begin{align*}
\sum_{I\in \TT}h_I^{2(1-\alpha-\beta)}
 \norm{\rho_I^\beta\RLder v_I^{\rm far}}_{L^2(I)}^2
 \lesssim \sum_{I\in \TT}\norm{M^-v_\TT}_{L^2(I)}^2 = \norm{M^-v_\TT}_{L^2(0,T)}^2 \lesssim\norm{v_\TT}_{L^2}^2,
\end{align*}
where we used $L^2$-stability of the Hardy--Littlewood maximal operator. This shows the far field estimate.
\end{proof}

We also require a version of the inverse estimate applied to bounded discrete functions.

\begin{lemma}
\label{lem:weighted-fractional-inverse-linfty}
Let $0\leq\beta< 1/2$ satisfy $1/2 < \alpha+\beta$.
Then, there exists a constant $C_{\infty}>0$, depending only on
$\alpha,\beta$ and $p$, such that, for every
$v_\TT\in \mathcal{P}^p(\TT)$ and every $I=(a,b)\in\TT$,
\begin{equation}
\label{eq:weighted-fractional-inverse-linfty}
    h_I^{1-\alpha-\beta}
    \norm{\rho_I^\beta
          D_0^{1-\alpha,\mathrm{RL}}v_\TT}_{L^2(I)}
    \le C_{\infty}h_I^{1/2}
          \norm{v_\TT}_{L^\infty(0,T)}.
\end{equation}
% In particular, the discrete solutions $U_\TT$ from
% Lemma~\ref{lem:uniform-discrete-bound} satisfy
% \begin{equation}
% \label{eq:bounded-solution-weighted-derivative}
%     h_I^{1-\alpha-\beta}
%     \norm{\rho_I^\beta U_\TT'}_{L^2(I)}
%     \le C_{\infty}B h_I^{1/2}.
% \end{equation}
\end{lemma}

\begin{proof}
Fix $I=(a,b)\in\TT$. Analogously to the proof of Proposition~\ref{pro:Tmonotonicity}, but now with respect to the element $I\in\TT$, we split for $t\in I$ into a current element and a history contribution,
\begin{align*}
  \RLint{\alpha}v_\TT(t) = J_a^\alpha v_\TT(t) + H_I v_\TT(t), \qquad H_I v_\TT(t) := \frac{1}{\Gamma(\alpha)}\int_0^a (t-s)^{\alpha-1}v_\TT(s)\,ds.
\end{align*}
Differentiating the history term and integrating by parts in the current element contribution gives
\begin{align*}
  \Gamma(\alpha) D_0^{1-\alpha,\mathrm{RL}}v_\TT(t) 
  &=
    \Gamma(\alpha) \frac{d}{dt}\big(J_a^\alpha v_\TT + H_I v_\TT\big)(t) \\
    &=
    (\alpha-1)\int_0^a
        (t-s)^{\alpha-2}v_\TT(s)\,ds\\
    &\quad+v_\TT(a+)\rho_I(t)^{\alpha-1}
      +\int_a^t(t-s)^{\alpha-1}v_\TT'(s)\,ds.
\end{align*}
The history term satisfies
\begin{align*}
    \left|
       (\alpha-1)\int_0^a
       (t-s)^{\alpha-2}v_\TT(s)\,ds
    \right|
    &\le \norm{v_\TT}_{L^\infty(0,T)}\bigl(\rho_I(t)^{\alpha-1}-t^{\alpha-1}\bigr)
    \le \norm{v_\TT}_{L^\infty(0,T)}\rho_I(t)^{\alpha-1}.
\end{align*}
For the current element contribution, we observe by $|v_\TT(a+)|\le \norm{v_\TT}_{L^\infty(0,T)}$ as well as by using a 
polynomial inverse inequality that
\begin{align*}
    \left|\int_a^t(t-s)^{\alpha-1}v_\TT'(s)\,ds\right|
    \leq \frac{\rho_I(t)^\alpha}{\alpha}\norm{v_\TT'}_{L^\infty(I)}
    \leq \frac{\widetilde C_p}{\alpha h_I}\rho_I(t)^\alpha \norm{v_\TT}_{L^\infty(0,T)}
    \leq \frac{\widetilde C_p}{\alpha}\rho_I(t)^{\alpha-1} \norm{v_\TT}_{L^\infty(0,T)},
\end{align*}
where $\widetilde C_p$ denotes the constant of the polynomial inverse inequality $\norm{v_\TT'}_{L^\infty(I)}\leq \widetilde C_p h_I^{-1}\norm{v_\TT}_{L^\infty(I)}$, which depends only on $p$.
Combining all estimates gives
$$
    \left|D_0^{1-\alpha,\mathrm{RL}}v_\TT(t)\right|
    \le C_{\alpha,p}\norm{v_\TT}_{L^\infty(0,T)}\rho_I(t)^{\alpha-1}.
$$
Consequently, taking squares and integrating over $I$ yields
\begin{align*}
    \norm{\rho_I^\beta
          D_0^{1-\alpha,\mathrm{RL}}v_\TT}_{L^2(I)}^2
    &\le C_{\alpha,p}^2\norm{v_\TT}_{L^\infty(0,T)}^2
          \int_0^{h_I} s^{2(\alpha+\beta-1)}\,ds\\
    &=\frac{C_{\alpha,p}^2}
            {2(\alpha+\beta)-1}
      \norm{v_\TT}_{L^\infty(0,T)}^2h_I^{2(\alpha+\beta)-1}.
\end{align*}
Multiplication with $h_I^{2(1-\alpha-\beta)}$ and taking square
roots prove \eqref{eq:weighted-fractional-inverse-linfty}.
\end{proof}

\section{Optimality of adaptive time stepping}
\label{sec:optimality}

In this section, we prove our main result, Theorem~\ref{thm:optimality}, on rate optimality of the adaptive Petrov--Galerkin method.
We follow the abstract framework of \cite{CFPP2014}, which reduces rate optimality to four properties of the estimator and the discrete solutions, the so-called axioms of adaptivity, where we use the relaxed form of quasi-orthogonality from \cite{Fei2022}.
The weighted inverse estimates of Section~\ref{sec:reliability} and the uniform bounds of Section~\ref{sec:Tmonotonicity} enter the proofs of stability (A1) and reduction (A2), while $T$-monotonicity is the key to quasi-orthogonality (A3) and discrete reliability (A4).

The axioms read as: For any refinement $\mathcal{T}$ obtained via recurrent bisections of the initial mesh $\mathcal{T}_0$ and any refinement $\widehat\TT$ of $\TT$ satisfying the local comparability condition \eqref{eq:comparability} and corresponding discrete solutions $U_\TT \in X^p_{\TT}, U_{\widehat\TT} \in X^p_{\widehat\TT}$: 
\begin{itemize}
\item[(A1)] Stability on non-refined elements: There holds 
\begin{align*}
\left| \Big( \sum_{I \in \TT \cap \widehat\TT} \eta_\TT(I)^2 \Big)^{1/2} - \Big(\sum_{I \in \TT \cap \widehat\TT} \eta_{\widehat\TT}(I)^2 \Big)^{1/2} \right|
\le C_{\rm stab} \, \norm{U_\TT - U_{\widehat\TT}}_{X^\alpha}.
\end{align*}
\item[(A2)] Reduction on refined elements: There holds 
\begin{align*}
 \sum_{I \in \widehat\TT \backslash \TT} \eta_{\widehat\TT}(I)^2
 \le q_{\rm red} \,  \sum_{I \in \TT \backslash \widehat \TT} \eta_\TT(I)^2 + C_{red}\norm{U_\TT - U_{\widehat\TT}}_{X^\alpha}^2
\end{align*}
with a constant $q_{\rm red} < 1$.
\item[(A3)] Quasi-orthogonality: Consider a sequence of consecutively refined meshes $(\TT_\ell)_{\ell\geq 0}$ and corresponding discrete solutions $(U_{\TT_\ell})_{\ell \geq 0}$.
Then, there exists a constant $C_{\rm orth} > 0$ such that for all $n\geq 1$ and $\ell \geq 0$ there holds
\begin{align*}
\sum_{j = \ell}^{\ell+n-1} \norm{U_{\TT_{j+1}}-U_{\TT_j}}_{X^\alpha}^2  \leq C_{\rm orth} n^{1-\delta}\norm{U_{\TT_{n+\ell}}-U_{\TT_\ell}}_{X^\alpha}^2
\end{align*}
with some $1>\delta >0$.

\item[(A4)] Discrete reliability:
\rm
There holds
\begin{align*}
 \norm{U_\TT - U_{\widehat\TT}}_{X^\alpha}^2
 \le C_{\rm drel} \, \sum_{I \in \TT \backslash \widehat \TT} \eta_\TT(I)^2.
\end{align*}
\end{itemize}
The remainder of this section is dedicated to the proof of the axioms. 
\subsection{Proof of (A1)}
We show stability on non-refined elements.
Write $U_\TT= u_0+\RLint{\alpha} q_\TT$ and $U_{\Th}=u_0+\RLint{\alpha}q_{\Th}$.

On the common mesh elements, the reverse triangle inequality implies
\begin{align}\label{eq:A1tmp1}
\left| \left( \sum_{I \in \TT \cap \widehat\TT} \eta_\TT(I)^2 \right)^{1/2} - \left(\sum_{I \in \TT \cap \widehat\TT} \eta_{\widehat\TT}(I)^2 \right)^{1/2} \right|^2
&\leq  
 \sum_{I \in \TT \cap \widehat\TT}
 h_I^{2(1-\beta)}
 \norm{\rho_I^\beta(\Rh'-\R')}_{L^2(I)}^2.
\end{align}
The derivative of the residual is given by
\begin{align}\label{eq:derivative_residual}
\R' = q_\TT' - \frac{d}{dt}f(\cdot,U_\TT) = 
q_\TT' - \partial_tf(\cdot,U_\TT) - \partial_u f(\cdot,U_\TT)U_\TT'.
\end{align}
Since $q_{\widehat{\TT}}-q_\TT\in
 \mathcal{P}^p(\widehat{\TT})$, a polynomial inverse
inequality and definition of the $X^\alpha$-norm give
\begin{align*}
 \sum_{I \in \TT \cap \widehat\TT} h_I^{2(1-\beta)}
 \norm{\rho_I^\beta (q_{\widehat{\TT}}'-q_\TT')}_{L^2(I)}^2 \lesssim \sum_{I \in \TT \cap \widehat\TT} \norm{q_{\widehat{\TT}}-q_\TT}_{L^2(I)}^2 \leq \norm{U_\TT - U_{\widehat\TT}}_{X^\alpha}^2.
\end{align*}
Lipschitz continuous differentiability implies
\begin{align*}
 \sum_{I \in \TT \cap \widehat\TT} h_I^{2(1-\beta)}
 \norm{\rho_I^\beta (\partial_t f(\cdot,U_{\Th})-\partial_tf(\cdot,U_\TT))}_{L^2(I)}^2 
 &\leq L_2^2 \sum_{I \in \TT \cap \widehat\TT}h_I^{2(1-\beta)} \norm{\rho_I^\beta(U_{\widehat{\TT}}-U_\TT)}_{L^2(I)}^2 \\
 &\leq L_2 ^2T^2 \norm{U_\TT - U_{\widehat\TT}}_{L^2(0,T)}^2 \lesssim T^{2+2\alpha} \norm{U_\TT - U_{\widehat\TT}}_{X^\alpha}^2.
\end{align*}
For the product term in \eqref{eq:derivative_residual}, we use the Lipschitz assumption together with boundedness of the discrete solutions to estimate
\begin{align*}
|\partial_u f(\cdot,U_{\Th})U_{\Th}'-\partial_u f(\cdot,U_\TT)U_\TT'| &\leq |\partial_u f(\cdot,U_{\Th})-\partial_u f(\cdot,U_\TT)||U_\TT'| + |\partial_u f(\cdot,U_{\Th})||U_{\Th}'-U_\TT'| \\
& \leq L_2 |U_{\Th}-U_\TT||U_\TT'| + L_1|U_{\Th}'-U_\TT'|
\end{align*}
For the last term, we use $U_{\Th}'-U_\TT'=D_0^{1-\alpha,\mathrm{RL}}(q_{\widehat{\TT}}-q_\TT)$ together with Lemma~\ref{lem:weighted-fractional-inverse} applied on the fine mesh to obtain
\begin{align}\label{eq:A1tmp2}
 \sum_{I \in \TT \cap \widehat\TT} h_I^{2(1-\beta)}
       \norm{\rho_I^\beta (U_{\Th}'-U_\TT')}_{L^2(I)}^2
    &\lesssim T^{2\alpha}\norm{U_{\Th}-U_\TT}_{X^\alpha}^2.
\end{align}
To estimate the nonlinear product, we first control the elementwise $L^\infty$-norm of $U_{\Th}-U_\TT$. Absolute continuity and averaging
the fundamental theorem of calculus over $I$ yields
\begin{align*}
    \norm{U_{\Th}-U_\TT}_{L^\infty(I)}
    &\le h_I^{-1}\int_I|U_{\Th}(s)-U_\TT(s)|\,ds+\int_I|U_{\Th}'(s)-U_\TT'(s)|\,ds\\
    &\le h_I^{-1/2}\norm{U_{\Th}-U_\TT}_{L^2(I)}
       +\frac{h_I^{1/2-\beta}}{\sqrt{1-2\beta}}
          \norm{\rho_I^\beta (U_{\Th}'-U_\TT')}_{L^2(I)}.
\end{align*}
Squaring, multiplying by $h_I$, and summing together with \eqref{eq:A1tmp2} gives
\begin{align*}
 \sum_{I \in \TT \cap \widehat\TT} h_I\norm{U_{\Th}-U_\TT}_{L^\infty(I)}^2
    &\le 2\norm{U_{\Th}-U_\TT}_{L^2(0,T)}^2
       +\frac{2}{1-2\beta}  \sum_{I \in \TT \cap \widehat\TT}
          h_I^{2(1-\beta)}\norm{\rho_I^\beta (U_{\Th}'-U_\TT')}_{L^2(I)}^2 \\
    &\lesssim T^{2\alpha}\norm{U_{\Th}-U_\TT}_{X^\alpha}^2.
\end{align*}
Lemma~\ref{lem:weighted-fractional-inverse-linfty} applied to $q_\TT$, together with $U_\TT'=\RLder q_\TT$ from Lemma~\ref{lem:weightedL2}~(i) and $\norm{q_\TT}_{L^\infty(0,T)}\leq B$ from Lemma~\ref{lem:uniform-discrete-bound}, gives $h_I^{1-\beta}\norm{\rho_I^\beta U_\TT'}_{L^2(I)} \leq C_\infty B h_I^{\alpha+1/2}$ for all $I\in\TT$. This implies
\begin{align*}
 \sum_{I \in \TT \cap \widehat\TT}  h_I^{2(1-\beta)}
       \norm{\rho_I^\beta |U_{\Th}-U_\TT|\,|U_\TT'|}_{L^2(I)}^2
    &\le C_\infty^2B^2  \sum_{I \in \TT \cap \widehat\TT}
          h_I^{2\alpha+1}\norm{U_{\Th}-U_\TT}_{L^\infty(I)}^2\\
    &\lesssim B^2T^{4\alpha}\norm{U_{\Th}-U_\TT}_{X^\alpha}^2.
\end{align*}
Combining all estimates into \eqref{eq:A1tmp1} and taking square roots shows the claimed stability result. \qed

\subsection{Proof of (A2)}
We now show reduction on refined elements.
We use element bisection, therefore, for every $I \in \TT\setminus\Th$ and all descendants $J \in \Th\setminus\TT$ with $J \subset I$, there holds $h_J\le \frac{1}{2} h_I$. %for some uniform $q_{\rm red} \in (0,1)$. 
Writing $U_\TT= u_0+\RLint{\alpha} q_\TT$ and $U_{\Th}=u_0+\RLint{\alpha}q_{\Th}$, we obtain
\begin{align*}
 \Rh=\R + q_{\Th}-q_\TT -(f(\cdot,U_{\Th}) - f(\cdot,U_\TT)).
\end{align*}
For all descendants $J\subset I$, we have with Young's inequality for some $\delta > 0$
\begin{align}\label{eq:descendant_estimate}
 \sum_{J \subset I} \eta_{\widehat\TT}(J)^2 
  \leq 
  \sum_{J \subset I} h_J^{2(1-\beta)}\Big( &(1+\delta)\norm{\rho_J^\beta\R'}^2_{L^2(J)} \nonumber\\
  &+(1+\delta^{-1})\norm{\rho_J^\beta( q_{\Th}'-q_\TT'-f(\cdot,U_{\Th})' + f(\cdot,U_\TT)')}^2_{L^2(J)}\Big) 
\end{align} 
For the first term in \eqref{eq:descendant_estimate}, we use
$\rho_J(t)\le \rho_I(t)$ for $t\in J$ and $h_J\le h_I/2$ to obtain
\begin{align*}
(1+\delta)\sum_{J\subset I} h_J^{2(1-\beta)}
  \norm{\rho_J^\beta\R'}_{L^2(J)}^2
&\le (1+\delta)2^{-2(1-\beta)}h_I^{2(1-\beta)}
     \sum_{J\subset I}\norm{\rho_I^\beta\R'}_{L^2(J)}^2 \\
&= q_{\rm red}\,\eta_\TT(I)^2,
\end{align*}
where $q_{\rm red}:=(1+\delta)2^{-2(1-\beta)}$. Fix $\delta>0$ so
that $q_{\rm red}<1$.
For the second term in \eqref{eq:descendant_estimate}, we apply the same arguments as in the proof of \textup{(A1)}, now on the fine mesh $\Th$ to the elements $J \in \Th\setminus\TT$. This gives
\begin{align*}
 (1+\delta^{-1})\sum_{J\in\Th\setminus\TT} h_J^{2(1-\beta)}
    \norm{\rho_J^\beta
      \bigl[q_{\Th}-q_\TT-f(\cdot,U_{\Th})+f(\cdot,U_\TT)\bigr]'}_{L^2(J)}^2
 \le C_{\rm red}\norm{U_{\Th}-U_\TT}_{X^\alpha}^2
\end{align*}
with a constant $C_{\rm red}$ independent of the meshes. Summing \eqref{eq:descendant_estimate} over $I\in\TT\setminus\Th$ proves \textup{(A2)}.

\subsection{Proof of (A3)}

Combining Section~2 and Theorem~1 of \cite{FN2026} reduces quasi-orthogonality to T-monotonicity for a family of discrete subspaces. 
For that purpose, we reformulate Proposition~\ref{pro:Tmonotonicity} in terms of linear spaces by using $u = u_0 +\RLint{\alpha} q \in X^\alpha_{u_0}$ with $q \in L^2(0,T)$. Then, defining $ B(q):=q-f(\cdot,u_0+J_0^\alpha q)$ and $Sq:=\omega_0q$, with $\omega_0$ chosen as in Proposition~\ref{pro:Tmonotonicity}, for $q\in L^2(0,T)$, we have that 
$B:L^2(0,T)\to L^2(0,T)$ is
Lipschitz continuous and $S$ is a bounded isomorphism of
$L^2(0,T)$ that maps each space $\mathcal{P}^p(\mathcal T_j)$ onto itself.
Proposition~\ref{pro:Tmonotonicity} implies that
$$
 (B(q)-B(r),S(q-r))_{L^2(0,T)}
 \geq C\|q-r\|_{L^2(0,T)}^2
 \qquad\text{for all }q,r\in \mathcal{P}^p(\mathcal T_\ell),
$$
with a uniform constant $C>0$,
for any conforming refinement $\TT_\ell$ of $\TT_0$ satisfying \eqref{ass:mesh_fineness}. 
The solution $q_{\TT_\ell}\in\mathcal{P}^p(\TT_\ell)$ of \eqref{eq:nonlinear-discrete} satisfies
$(B(q_{\TT_\ell}),v)_{L^2(0,T)}=0$ for all
$v\in \mathcal{P}^p(\mathcal T_\ell)$.
Since the discrete spaces are nested, we can employ \cite[Section~2]{FN2026} and directly obtain (A3).

\subsection{Proof of (A4)}
Discrete reliability follows directly from T-monotonicity and Galerkin orthogonality.

Let $\Pi_{\widehat\TT}:L^2(0,T)\to \mathcal{P}^p(\widehat\TT)$ be the elementwise $L^2$-projection.
Then, Proposition~\ref{pro:Tmonotonicity} gives
\begin{align*}
C \norm{U_\TT - U_{\widehat\TT}}_{X^\alpha}^2
 &\leq\skp{A(U_{\Th})-A(U_\TT)}{T(U_{\Th}) - T(U_\TT)} = -\skp{R_\TT}{T(U_{\Th}) - T(U_\TT)} \\
 &= -\skp{\Pi_{\widehat\TT}R_\TT}{T(U_{\Th}) - T(U_\TT)} \lesssim \norm{\Pi_{\widehat\TT} R_\TT}_{L^2(0,T)}\norm{U_{\Th} - U_\TT}_{X^\alpha}
\end{align*}
If $I$ is an unrefined coarse interval, then $\Pi_{\widehat\TT} R_\TT|_I = 0$ and we can estimate using the weighted Poincar\'e inequality \eqref{eq:poincare}
\begin{align*}
\norm{\Pi_{\widehat\TT} R_\TT}_{L^2(0,T)}^2 \leq \sum_{I \in \TT \backslash \widehat \TT}\norm{R_\TT}_{L^2(I)}^2 \lesssim \sum_{I\in \TT\setminus\Th} \eta_\TT(I)^2. 
\end{align*}
This shows (A4). \qed

\subsection{Proof of Theorem~\ref{thm:optimality}}

Our main result follows from application of the framework \cite{CFPP2014}.
Let $\TT_0$ be a uniform mesh that satisfies \eqref{ass:mesh_fineness}, and abbreviate $\eta_\ell:=\eta_{\TT_\ell}$ for $\ell\geq 0$.
Stability (A1), reduction (A2), and D\"orfler marking imply estimator
reduction
$$
 \eta_{\ell+1}^2\leq q_{\rm est}\eta_\ell^2+C_{\rm est}\|U_{\TT_{\ell+1}}-U_{\TT_\ell}\|_{X^\alpha}^2,
 \qquad 0<q_{\rm est}<1.
$$
Furthermore, (A1), (A2), and (A4), applied to any nested pair of meshes,
give quasi-monotonicity
$\eta_{\ell+k}^2\leq C_{\rm mon}\eta_\ell^2$ for all $\ell,k\geq0$. 
Using the relaxed quasi-orthogonality (A3) and (A4), we obtain
\begin{align}\label{eq:quasi_ortho_esti}
  \sum_{j = \ell}^{\ell + n-1}\|U_{\TT_{j+1}}-U_{\TT_j}\|_{X^\alpha}^2 \leq C_{\rm orth} n^{1-\delta}\|U_{\TT_{\ell+n}}-U_{\TT_\ell}\|_{X^\alpha}^2 \leq C n^{1-\delta} \eta_\ell^2.
\end{align}
Consequently, we can employ \cite[Lem.~5, Lem.~6, Rem.~7]{Fei2022} together with \eqref{eq:quasi_ortho_esti} to obtain r-linear convergence of the error estimator 
$$
 \eta_{\ell+k}^2\leq C_{\rm conv}q_{\rm conv}^{\,k}\eta_\ell^2.
$$
Together with (A1), (A4), quasi-minimal marking, and the mesh closure and overlay estimates, linear convergence allows us to apply
\cite[Prop.~4.12, Lem.~4.14, Prop.~4.15]{CFPP2014}, which proves \eqref{eq:optimality1} for sufficiently small marking parameters.
Reliability from Lemma~\ref{lem:reliability} then gives \eqref{eq:optimality2}. \qed

\section{Numerical examples}
\label{sec:numerics}
In this section, we describe how our Petrov--Galerkin scheme can be implemented for nonlinear fractional ODEs and then present multiple numerical examples, inspired by problems in physics and medicine, that confirm the optimal convergence behavior of our adaptive algorithm steered by the weighted residual error estimator. 

Our benchmark examples are a simple linear fractional ODE with different values of $\alpha$ as well as with a discontinuous right-hand side and a Bagley-Torvik linear plate model, which leads to a system of fractional ODEs. For nonlinear fractional ODEs, we consider two types of fractional pendulums, the fractional van der Pol equations as well as a fractional version of the Michaelis-Menten equation from enzyme kinetics.
\bigskip

By definition of the $X^\alpha$-norm, we have that the best-approximation error of a solution of a fractional ODE $u = u_0 + \RLint{\alpha}q$ in our discrete space $X^p_\TT$ is given by the best approximation of $q$ from $\mathcal{P}^p(\TT)$ in the $L^2$-norm. Thus, we expect that the optimal convergence orders attainable by our Petrov--Galerkin discretization are $N^{-(p+1)}$.

\subsection{Implementation details}
In the following, we describe the realization of our nonlinear Petrov--Galerkin method.
On each interval $I \in \TT$, we approximate $D^\alpha u$ by a polynomial $q_\TT|_I$ of degree at most $p$ and then reconstruct $U_\TT = u_0 + \RLint{\alpha} q_\TT$. As mentioned in previous sections, this can be done in a time-stepping fashion consecutively for all time intervals. 

We represent the polynomial $q_\TT|_I = \sum_{m=0}^p c_m P_m$ in a shifted Legendre basis $\{P_m \;:\; m=0,\dots,p\}$, where the coefficients $c_m$ are determined by the nonlinear system of equations
$$
\int_I (q_\TT(t) - f(t,U_\TT)) v(t) dt = 0 \qquad \forall v \in \mathbb{P}_p(I).
$$
Transformation of $I = (a,b)$ to $(0,1)$ and testing with $P_m$, using that $(P_m,P_j)_{L^2(0,1)} = \frac{\delta_{mj}}{2m+1}$, gives 
\begin{align}\label{eq:nonlinear_system}
\frac{c_m}{2m+1} = 
\int_0^1 f(a + h_It,U_\TT(a+h_I t)) P_m(t) dt, \qquad m = 0,\dots,p.
\end{align}
Define the
Gau\ss-Jacobi quadrature nodes $\xi_i$ and weights $\omega_i$, $i = 1,\dots,n_Q$ on $[0,1]$ and approximate the outer integral by first subtracting the left-endpoint value of the nonlinear term
\begin{align*}
\int_0^1 f(a + h_It,U_\TT(a+h_I t)) P_m(t) dt &= \delta_{m0} f(a,U_\TT(a)) \\
&\qquad+ 
\int_0^1 t^\alpha \frac{f(a + h_It,U_\TT(a+h_I t))-f(a,U_\TT(a))}{t^\alpha} P_m(t) dt  \\
&\approx \delta_{m0} f(a,U_\TT(a)) \\
&\qquad + \sum_{i=1}^{n_Q} \omega_i\Big( \frac{f(a + h_I\xi_i,U_\TT(a+h_I \xi_i))-f(a,U_\TT(a))}{\xi_i^\alpha}\Big)P_m(\xi_i).
\end{align*}
We note that subtracting the history part and division by $t^\alpha$ provides a correction for the most singular term in the asymptotic expansion of $U_\TT(a+h_I t)$.

The calculation of $U_\TT(a + h_I\xi_i)$ requires $\RLint{\alpha} q_\TT(a + h_I\xi_i)$, which can be realized with Gau\ss-Jacobi quadrature with weight $(1-t)^{\alpha-1}$ as well. We take $\lceil\frac{p+1}{2}\rceil$ quadrature points, which integrates the polynomial integrand for the current interval exactly. Nearby history intervals are treated in the same way. For more distant history intervals, we use standard Gau\ss-Legendre quadrature. 
For our calculations, we take 64 quadrature points for these rules which leads to sufficiently accurate evaluations of the integrals. 
In the same way, the weighted residual error indicators are calculated with Gau\ss-Jacobi quadrature.

Inserting everything into \eqref{eq:nonlinear_system} gives a nonlinear system of $(p+1)d$ equations for the $(p+1)d$ unknown coefficients $c_m$ on each time interval by applying everything component-wise. We solve this with a trust-region type Newton method, the Powell hybrid method, \cite{Pow1970}, with a stopping tolerance of $2\cdot 10^{-12}$.

 We start all adaptive runs on a coarse uniform mesh and use the Dörfler marking parameter $\theta = 0.5$. While these parameter choices might not satisfy the smallness conditions in our existence and optimality statements, our algorithm still produces  approximations converging with optimal orders.

\pgfplotsset{
  compat=1.18,
  relax axis/.style={
    scale only axis, width=.395\linewidth, height=45mm,
    grid=major, grid style={dashed,gray!30},
    tick align=outside, xtick pos=bottom, ytick pos=left,
    ticklabel style={font=\scriptsize}, label style={font=\footnotesize},
    title style={font=\footnotesize}, mark size=1.5pt,
    legend cell align=left, legend style={font=\scriptsize,draw=none,fill=none},
    unbounded coords=discard, filter discard warning=false,
  },
  degree 0/.style={blue,mark=*},
  degree 1/.style={red,mark=square*},
  degree 2/.style={orange!85!black,mark=diamond*},
  % one panel per polynomial degree in the cell-width plots
  cell panel/.style={relax axis,width=62mm,xminorticks=false,yminorticks=false},
}
\colorlet{deg0}{blue}\colorlet{deg1}{red}\colorlet{deg2}{orange!85!black}\colorlet{deg3}{violet}

\subsection{Fractional relaxation}

\begin{figure}[ht]
\begin{center}
\includegraphics{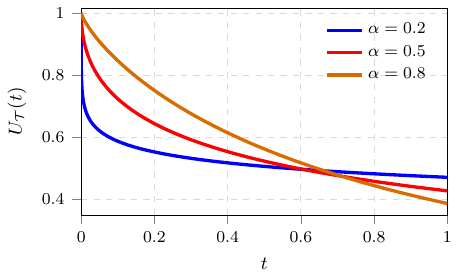}
\includegraphics{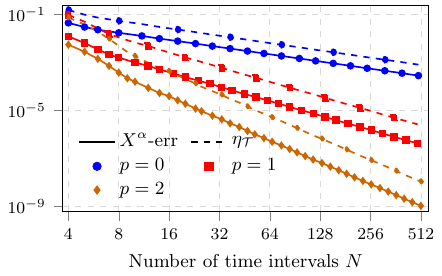}
 \caption{Fractional relaxation ODE: Numerical solution plot (left); error estimator and $X^\alpha$-errors between known exact solution and Petrov--Galerkin approximation for $\alpha = 1/2$ (right).}
  \label{fig:relaxation_solution}
 \end{center}
\end{figure}

Our first test case is the linear fractional relaxation problem
\begin{align*}
\Caputo u &= -u \qquad t \in (0,1) \\
u(0) &=1.
\end{align*}
For this fractional ODE and $\alpha = 1/2$, a closed form solution exists as $u(t) = e^t(1-\operatorname{erf}(\sqrt{t}))$ with the error function $\operatorname{erf}$. For small $t>0$, this solution behaves like $1-c\sqrt{t}$ and thus is not continuously differentiable. The left plot of Figure~\ref{fig:relaxation_solution} shows the numerically computed solutions on the finest mesh with $p=2$ for different values of $\alpha$.
\bigskip

The right plot of Figure~\ref{fig:relaxation_solution} confirms the reliability statement of Section~\ref{sec:reliability} as we compare the values of the error estimator with the exact solution in the $X^\alpha$-norm (computed with Gau\ss-Jacobi quadrature) on adaptive meshes. 

\begin{figure}[ht]
\begin{center}
\includegraphics{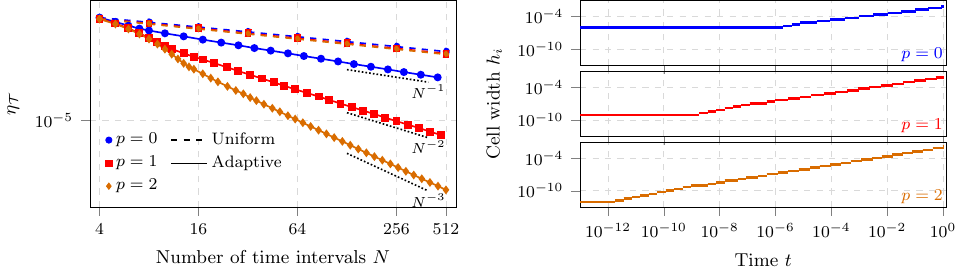}
\includegraphics{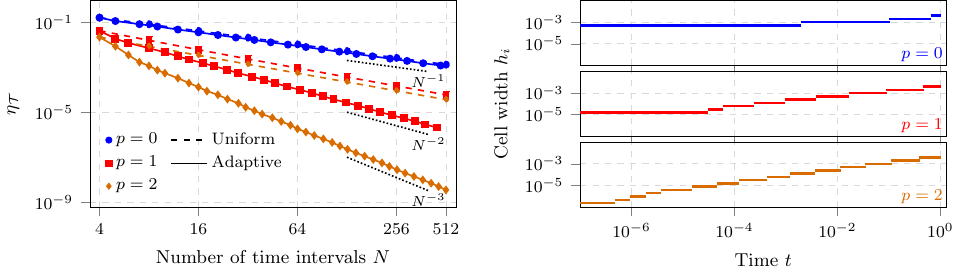}
 \caption{Fractional relaxation ODE: Convergence of the Petrov--Galerkin scheme (left) and cell widths $h_i$ of the final adaptive meshes for each polynomial degree $p$ (right). Top row: $\alpha = 0.2$, bottom row: $\alpha = 0.8$.}
\label{fig:relaxation_convergence}
 \end{center}
\end{figure}

Figure~\ref{fig:relaxation_convergence} makes a convergence study for our adaptive algorithm for $\alpha =0.2$ (top row) and $\alpha = 0.8$ (bottom row), where we compare the value of the error estimator for both uniform and adaptive refinement for polynomial degrees $p=0,1,2$. Moreover, we show the distribution of the adaptively chosen grid points. 

As expected, uniform refinement is suboptimal due to the non-smooth behavior of solutions close to 0. While this is not yet apparent for lower order discretizations and values $\alpha > 0.5$, the behavior $u(t)-u(0) \sim t^{\alpha}/\Gamma(1+\alpha)$ close to 0 does not allow for optimal convergence for higher order discretizations.
In contrast, our adaptive algorithm attains the best possible convergence rates of order $N^{-(p+1)}$ by refining, up to mesh closure, primarily towards the initial time $t=0$.

%As a second relaxation example, we consider a creep after delayed loading in a fractional Kelvin-Voigt model, \cite{MS2011}. Here, the linear fractional ODE reads as 
%\begin{align*}
%\Caputo[1/2] u + 2u &= 3 H(t-0.5) \qquad t \in (0,2) \\
%u(0) &=0
%\end{align*}
%where $H$ denotes the Heaviside function. While this discontinuous right-hand side is not covered by our optimality analysis, the convergence analysis in Figure~\ref{fig:delayed_creep} still shows rate optimal convergence for our adaptive Petrov--Galerkin discretization. We note that the jump point is a mesh point for all adaptive meshes and thus the residual is still in $W^{1,1}$ on each mesh interval. In the adaptive mesh we still see concentration of the elements close to the singularity at position $t=0.5$ and the mesh closure in the algorithm is clearly visible in the mesh for $t<0.5$, where step sizes only gradually increase, even though the solution is zero.

%\begin{figure}[ht]
%\begin{center}
%  \def\plotalpha{0.5}%
%    \def\plotdata{plots/delayed_creep/solutions.txt}%
% \input{plots/delayed_creep/solutions}
%  \def\plotdata{plots/delayed_creep/convergence.txt}%
% \input{plots/delayed_creep/convergence}
% \caption{Delayed loading: Solution plot (top), convergence of the Petrov--Galerkin scheme (bottom left) and point distribution in the adaptive meshes (bottom right) for $\alpha =1/2$.}
%    \label{fig:delayed_creep}
% \end{center}
%\end{figure}

\subsection{Bagley-Torvik plate}

For a spring-mounted rigid plate moving in a viscous fluid, the force exerted by the fluid can be modeled with a derivative of order $3/2$,
\cite{TB1984}. The corresponding dimensionless differential equation for the displacement $x$ of the plate reads as 
$$
x''+\Caputo[3/2]x+x=1, \qquad x(0) = x'(0) = 0, \qquad t\in (0,4).
$$
Introducing the variables $u=(x,\Caputo[1/2]x,x',\Caputo[1/2]x')$ leads to the equivalent system of linear fractional ODEs  
\begin{align*}
 \Caputo[1/2]u&=(u_2,u_3,u_4,1-u_1-u_4) \qquad t\in (0,4) \\ 
 u(0)&=0.
\end{align*}

\begin{figure}[ht]
\begin{center}
\includegraphics{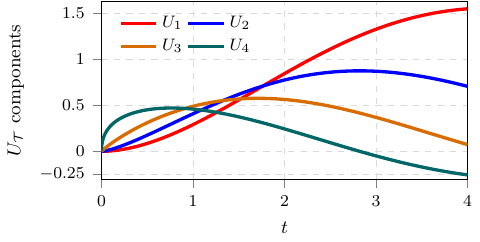}
\includegraphics{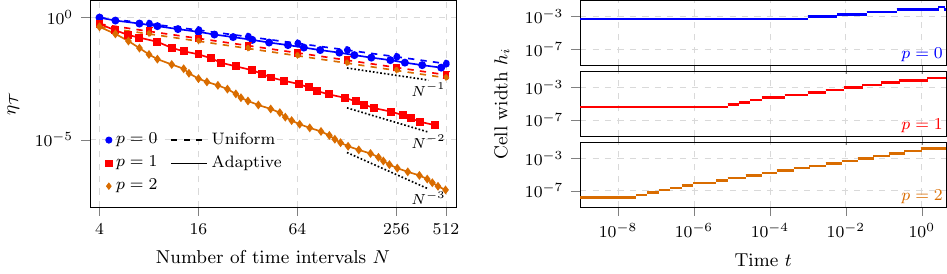}
 \caption{Bagley-Torvik plate: Solution plot (top), convergence of the Petrov--Galerkin scheme (bottom left) and cell widths $h_i$ of the final adaptive meshes for each polynomial degree $p$ (bottom right) for $\alpha =1/2$.}
   \label{fig:Bagley_Torvik}
 \end{center}
\end{figure}

Figure~\ref{fig:Bagley_Torvik} provides a solution plot for all components of the solution vector for the Petrov--Galerkin approximation. Moreover, the convergence and mesh size plots show the same optimality behavior as in the previous scalar linear fractional ODEs.

\subsection{Nonlinear example with interior singularity}
As a first nonlinear numerical example, we consider a manufactured fractional ODE which produces a singularity in higher derivatives of the solution. With $u_+(x) = \max\{u(x),0\}$, we solve
\begin{align*}
 \Caputo[1/2]u&=1+\frac{u_+^{9/4}}{1+u_+^{9/4}}, \qquad t \in (0,2)\\
 u(0)&=-\frac{2}{\sqrt{\pi}}.
\end{align*}
Here, the right-hand side satisfies Assumption~\ref{ass:f}. We write the solution as $u=u(0)+\RLint{1/2}q$, with $q \in C([0,T])$. $q$ has a singularity in the third derivative at $t=1$ but does not have a singularity at $t=0$, as it can be represented exactly by polynomials there. Thus we expect refinement towards $t=1$ for the higher order methods.

\begin{figure}[ht]
\begin{center}
\includegraphics{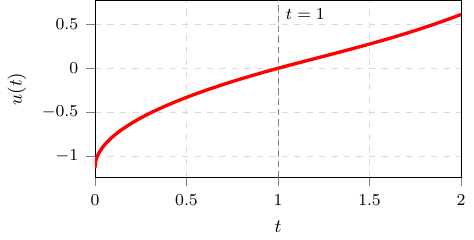}
\includegraphics{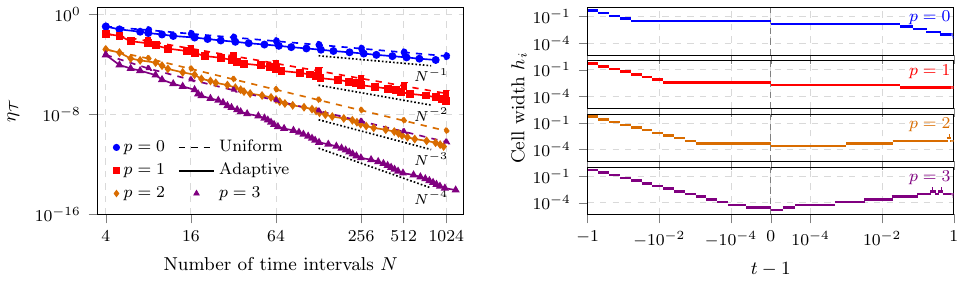}
 \caption{Nonlinear example with interior singularity: Solution plot (top), convergence of the Petrov--Galerkin scheme (bottom left) and cell widths $h_i$ of the final adaptive meshes for each polynomial degree $p$, plotted over $t-1$ on a symmetric logarithmic scale (bottom right) for $\alpha =1/2$.}
   \label{fig:nonlinear_singular}
 \end{center}
\end{figure}

In order to see this more clearly in the convergence rates, we included a computation with $p=3$ in the estimator convergence test in Figure~\ref{fig:nonlinear_singular}. There, the uniform convergence rate for $p=2$ slightly deteriorates and for $p=3$ clearly produces a reduced rate, while the adaptive algorithm retains the rates $N^{-(p+1)}$. In the mesh size plots, the mesh size closure is also clearly visible.

\subsection{Pulse-driven fractional pendulums}
As examples for nonlinear systems, we consider two simple fractional pendulum equations that, e.g., model the movement of a pendulum in a viscous liquid. 

\begin{figure}[ht]
\begin{center}
\includegraphics{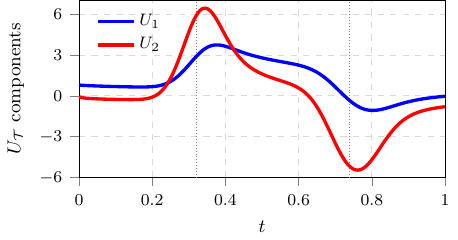}
\includegraphics{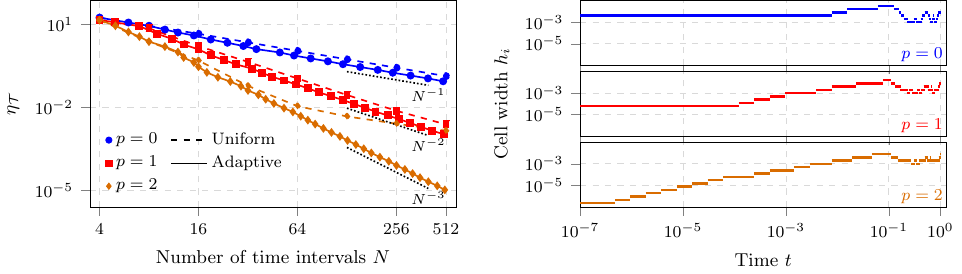}
 \caption{Fractional pendulum: Solution plot (top), convergence of the Petrov--Galerkin scheme (bottom left) and cell widths $h_i$ of the final adaptive meshes for each polynomial degree $p$ (bottom right) for $\alpha =0.35$.}
   \label{fig:coupled_sine}
 \end{center}
\end{figure}

We start with the fractional 
pendulum from~\cite{MM2019} and prescribe an external torque. This generalization of the classical pendulum replaces all derivatives in the first order system with Caputo fractional derivatives.
With $\alpha=0.35$ and $T=1$, we therefore solve
\begin{align*}
 \Caputo u_1 &= u_2\\
 \Caputo u_2 &= -\sin u_1-\tfrac12 u_2+g(t) \\ 
 (u_1(0),u_2(0))&=(0.8,0),
\end{align*}
where $g$ consists of two Gaussian pulses,
$$
 g(t)=18\exp\!\left(-\left(\frac{t-0.32}{0.07}\right)^2\right)
      -16\exp\!\left(-\left(\frac{t-0.74}{0.085}\right)^2\right).
$$
The right-hand side of the fractional ODE system satisfies Assumption~\ref{ass:f}.
Figure~\ref{fig:coupled_sine} shows the solution plots as well as the optimal convergence behavior of the Petrov--Galerkin scheme for the nonlinear fractional ODE system.
\bigskip

Retaining the classical inertia and using a Caputo damping torque, as in
the fractional pendulum model of~\cite[Eq.~(29)]{SH2005} gives a different generalization of the classical pendulum. With $\alpha = 1/3$ and $T=16$, we consider the nonlinear fractional ODE
$$
x'' + 0.2 \Caputo[1/3] x + \sin x = g(t),
  \qquad x(0)=0.8,\quad x'(0)=0
$$
using the same Gaussian pulses in $g$ as in the fractional pendulum above. 
For the Petrov--Galerkin method we write the model as six first-order
fractional equations with the common Caputo order $\alpha=1/3$, noting that  $u_1=x$, $u_2=\Caputo[1/3] x$, and $u_4=x'$,
\begin{align*}
  \Caputo[1/3] u_j &= u_{j+1}, \qquad\qquad j=1,\ldots,5,\\
  \Caputo[1/3] u_6 &= -\sin u_1-0.2u_2+g(t) \\
  u(0)&=(0.8,0,0,0,0,0)^T.
\end{align*}

\begin{figure}[ht]
\begin{center}
\includegraphics{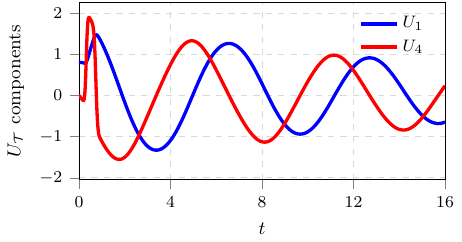}
\includegraphics{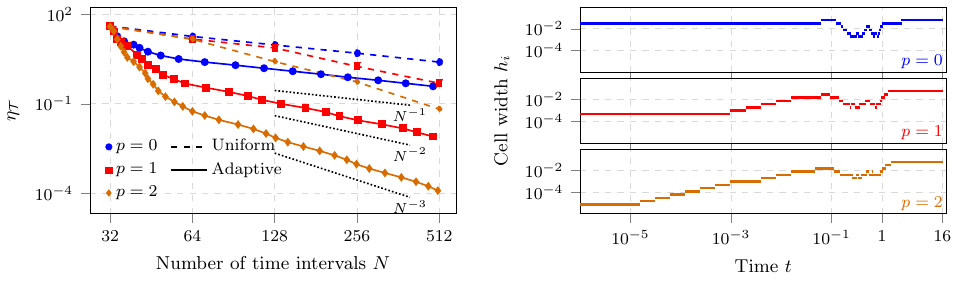}
 \caption{Damped fractional pendulum: Solution plot (top), convergence of the Petrov--Galerkin scheme (bottom left) and cell widths $h_i$ of the final adaptive meshes for each polynomial degree $p$ (bottom right) for $\alpha =1/3$.}
   \label{fig:damped_pendulum}
 \end{center}
\end{figure}

Figure~\ref{fig:damped_pendulum} shows the solution plots as well as the optimal convergence behavior of the Petrov--Galerkin scheme for the nonlinear fractional ODE system.

\subsection{Fractional van der Pol equation}
An active electrical oscillator with power-law memory in its storage elements can be modeled by 
a fractional van der Pol equation, \cite{FGLS2020}, which reads as 
\begin{align*}
\Caputo u_1 &= u_2 \qquad\qquad\qquad t \in (0,16) \\
\Caputo u_2 &= (1-u_1^2)u_2 - u_1 \\
(u_1(0),u_2(0)) &= (1,0).
\end{align*}

\begin{figure}[ht]
\begin{center}
\includegraphics{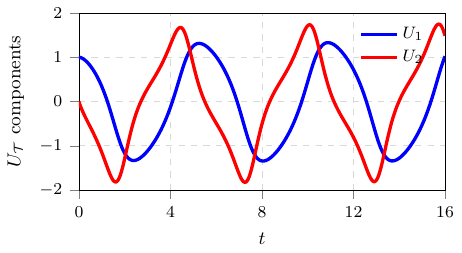}
\includegraphics{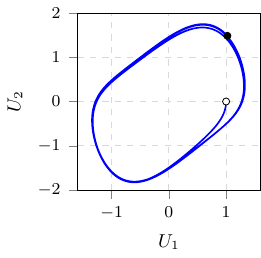}
\includegraphics{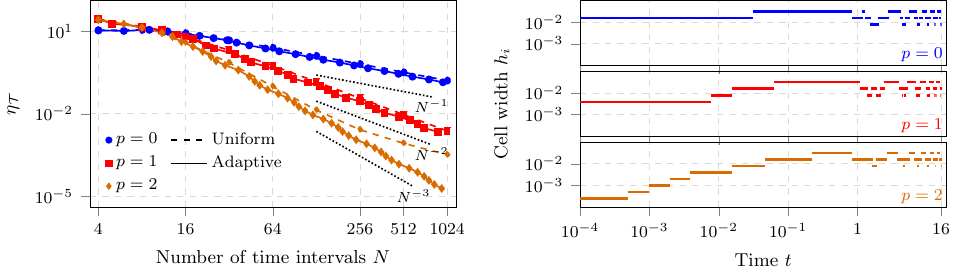}
 \caption{Fractional van der Pol: Solution plot (top left), phase plot (top right), convergence of the Petrov--Galerkin scheme (bottom left) and cell widths $h_i$ of the final adaptive meshes for each polynomial degree $p$ (bottom right) for $\alpha =0.85$.}
   \label{fig:fractional_vdP}
 \end{center}
\end{figure}

Figure~\ref{fig:fractional_vdP} shows a solution plot showing the oscillatory solution and its phase portrait. Even though the right-hand side is not globally Lipschitz, we still observe optimal convergence rates for the higher order adaptive Petrov--Galerkin discretization for the nonlinear fractional ODE system.

\subsection{Michaelis-Menten infusion}

The infusion of an intravenous drug that gets dissolved with limited metabolic capacity together with memory effects in drug disposition can be simulated by a fractional Michaelis-Menten type ODE, \cite{KD2023}. Making the external infusion for the concentration $u$ Gaussian driven leads to the 
nonlinear Caputo ODE
\begin{align*}
  \Caputo[0.72] u+\frac{1.2u}{0.25+u}
  &=2\exp\!\left(-\frac12
     \left(\frac{t-0.8}{0.045}\right)^2\right) \qquad  t \in (0,2.5) \\
  u(0)&=0.15.
\end{align*}

\begin{figure}[ht]
\begin{center}
\includegraphics{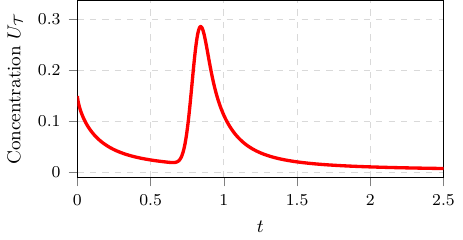}
\includegraphics{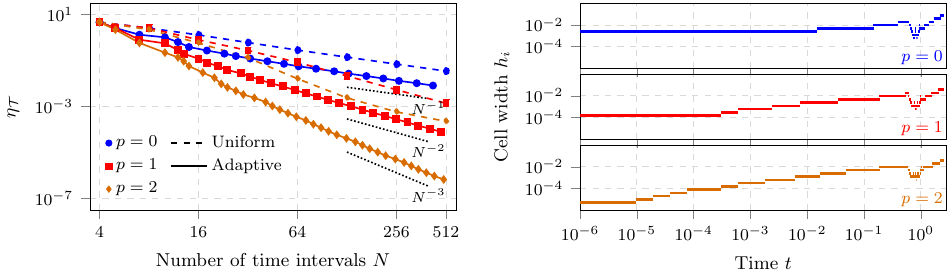}
 \caption{Michaelis-Menten infusion: Solution plot (top), convergence of the Petrov--Galerkin scheme (bottom left) and cell widths $h_i$ of the final adaptive meshes for each polynomial degree $p$ (bottom right) for $\alpha =0.72$.}
   \label{fig:Michaelis_Menten}
 \end{center}
\end{figure}

Figure~\ref{fig:Michaelis_Menten} shows the solution plot for the concentration as well as the optimal convergence behavior of the Petrov--Galerkin scheme for the nonlinear fractional ODE.

\bibliographystyle{alpha}
\bibliography{literature.bib}

\section*{Appendix: Instability of a $\PP^1/\PP^0$ Petrov--Galerkin method}

\newcommand{\PiTh}{\Pi_{\Th}}
\newcommand{\I}{I_{0+}}

In this section we investigate the classical Petrov--Galerkin method with the trial space
$$
 \mathcal{S}^1_0(\TT):= \{u \in C[0,T]\;:\; u(0)=0,\ u|_I \in \mathcal{P}^1(I) \text{ for all } I\in\TT\}
$$
of continuous piecewise linear functions with zero initial value and the test space $\mathcal{P}^0(\TT)$. We show that this method is not inf-sup stable for sufficiently small $\alpha$. This even holds on meshes that satisfy the comparability condition \eqref{eq:comparability}, i.e., $\frac12 \leq h_I/h_J \leq 2$ for all neighboring elements $I,J\in\TT$.

In particular, for $\alpha=1/100$, there are nested partitions $\TT_N$ of $(0,1)$, obtained by bisection from an arbitrarily fine uniform mesh, for which the discrete inf-sup constant tends to zero.
\bigskip

In order to see that, put $\beta=1-\alpha=0.99$, and let $\Pi_{\TT}$ be the cellwise
$L^2$-projection onto $\mathcal{P}^0(\TT)$. The discrete inf-sup constant of the linear problem $\Dalpha u = g$, $u(0)=0$, i.e., of the bilinear form $(\Dalpha w, v)_{L^2}$ on $\mathcal{S}^1_0(\TT)\times\mathcal{P}^0(\TT)$ with respect to the norms $\norm{\cdot}_{X^\alpha}$ and $\norm{\cdot}_{L^2}$, is
\begin{align*}
 \gamma_{\TT} := \inf_{0\ne w\in\mathcal{S}^1_0(\TT)}\ \sup_{0\ne v\in\mathcal{P}^0(\TT)}
 \frac{(\Dalpha w, v)_{L^2}}{\norm{w}_{X^\alpha}\norm{v}_{L^2}}
 = \inf_{0\ne w\in\mathcal{S}^1_0(\TT)}
 \frac{\norm{\Pi_{\TT}\Dalpha w}_{L^2}}{\norm{\Dalpha w}_{L^2}}.
\end{align*}
Since $w\mapsto w'$ is a bijection
from $\mathcal{S}^1_0(\TT)$ onto $\mathcal{P}^0(\TT)$ and
$\Dalpha w=\RLint{\beta}w'$ by Proposition~\ref{pro:caputo-consistency}, we obtain
\begin{align}\label{eq:infsup}
 \gamma_{\TT}=\inf_{0\ne q\in \mathcal{P}^0(\TT)}
 \frac{\norm{\Pi_{\TT}\RLint{\beta}q}_{L^2}}
      {\norm{\RLint{\beta}q}_{L^2}}.
\end{align}

\emph{Step 1: Geometric-chain obstruction.}
Consider successive cells $I_j=(t_{j-1},t_j)$, $j=1,2,\ldots$, of lengths $h_j=2^{j-1}h_1$, i.e., $t_j=t_0+(2^j-1)h_1$, and let $q$ be piecewise constant with $q|_{I_j}=:q_j$ and $q=0$ on $(0,t_0)$. Set
\[
 x_j:=h_j^{\beta+1/2}q_j,
 \qquad y_i:=h_i^{-1/2}\int_{I_i}(\RLint{\beta}q)(t)\,dt.
\]
Note that $|y_i|=\norm{\Pi_{\TT}\RLint{\beta}q}_{L^2(I_i)}$, i.e., the $y_i$ are the normalized cell averages of $\RLint{\beta}q$.

\emph{(a) The Toeplitz system.}
Since $q$ vanishes before $t_0$, we have $\RLint{\beta}q=\sum_j q_j\RLint{\beta}\chi_{I_j}$ with
\[
 \RLint{\beta}\chi_{I_j}(t)=\frac{1}{\Gamma(\beta+1)}\Big((t-t_{j-1})_+^{\beta}-(t-t_j)_+^{\beta}\Big),
\]
where $s_+:=\max\{s,0\}$. Integrating once more over $I_i$ gives
\[
 \int_{I_i}\RLint{\beta}\chi_{I_j}\,dt
 =\frac{1}{\Gamma(\beta+2)}\Big((t_i-t_{j-1})_+^{\beta+1}-(t_i-t_j)_+^{\beta+1}-(t_{i-1}-t_{j-1})_+^{\beta+1}+(t_{i-1}-t_j)_+^{\beta+1}\Big).
\]
This vanishes for $j>i$ by causality and equals $h_i^{\beta+1}/\Gamma(\beta+2)$ for $j=i$. For $k:=i-j\geq1$, we have $t_i-t_{j-1}=(2^{k+1}-1)h_j$, $t_i-t_j=(2^{k+1}-2)h_j$, $t_{i-1}-t_{j-1}=(2^{k}-1)h_j$ and $t_{i-1}-t_j=(2^{k}-2)h_j$, and therefore
\[
 \int_{I_i}\RLint{\beta}\chi_{I_j}\,dt=\frac{h_j^{\beta+1}}{\Gamma(\beta+2)}\,d_k,
 \qquad
 d_k:=(2^{k+1}-1)^{\beta+1}-(2^{k+1}-2)^{\beta+1}-(2^{k}-1)^{\beta+1}+(2^{k}-2)^{\beta+1}.
\]
With $d_0:=1$, inserting $q_jh_j^{\beta+1}=h_j^{1/2}x_j$ and $(h_j/h_i)^{1/2}=2^{-(i-j)/2}$ into the definition of $y_i$ yields the lower-triangular Toeplitz system
\begin{equation}\label{eq:toeplitz}
 y_i=\frac1{\Gamma(\beta+2)}\sum_{j=1}^i c_{i-j}x_j,
 \qquad c_k:=2^{-k/2}d_k,\quad c_0=1.
\end{equation}

\emph{(b) Binomial expansion of the coefficients.}
Let $k\geq1$ and abbreviate $b_m:=\binom{\beta+1}{m}$. We write
$2^{k+1}-1=2^{k+1}(1-2^{-k-1})$, $2^{k+1}-2=2^{k+1}(1-2^{-k})$, $2^k-1=2^k(1-2^{-k})$ and $2^k-2=2^k(1-2^{1-k})$, and use the binomial series $(1-s)^{\beta+1}=\sum_{m\geq0}(-1)^mb_ms^m$, which converges absolutely for $0\leq s\leq1$ since $\beta+1>0$. Collecting the four series by powers of $2^{-mk}$ gives
\begin{align*}
 d_k&=\sum_{m\geq0}(-1)^mb_m\Big(2^{(k+1)(\beta+1)}2^{-m(k+1)}-2^{(k+1)(\beta+1)}2^{-mk}-2^{k(\beta+1)}2^{-mk}+2^{k(\beta+1)}2^{m(1-k)}\Big)\\
 &=\sum_{m\geq0}(-1)^mb_m\,e_m\,2^{k(\beta+1-m)},
 \qquad e_m:=2^m+2^{\beta+1-m}-1-2^{\beta+1}.
\end{align*}
Since $e_0=0$, multiplication by $2^{-k/2}$ shows
\begin{align}\label{eq:coefficients}
  \begin{split}
     c_k&=\sum_{m=1}^{\infty}a_m\rho_m^k\quad(k\ge1),\\
 \rho_m&=2^{\beta+1/2-m},\\
 a_m&=(-1)^m\binom{\beta+1}{m}
      (2^m+2^{\beta+1-m}-1-2^{\beta+1}).
  \end{split}
\end{align}

\emph{(c) Positivity and decay of the coefficients.}
The last factor in $a_m$ factorizes as $e_m=(2^m-2^{\beta+1})(1-2^{-m})$. For $m=1$, this gives $e_1=1-2^{\beta}$ and hence $a_1=(\beta+1)(2^{\beta}-1)>0$. For $m\geq2$, we have $m>\beta+1$ and thus $e_m>0$. Moreover, since $0<\beta<1$,
\[
 (-1)^mb_m=\frac{(\beta+1)\beta}{m!}\prod_{l=1}^{m-2}(l-\beta)>0
 \qquad (m\geq2),
\]
so that $a_m>0$ for all $m\geq1$. Finally, $|b_m|\lesssim m^{-\beta-2}$ and $0<e_m\rho_m\leq2^m\rho_m=2^{\beta+1/2}$ imply $a_m\rho_m=O(m^{-\beta-2})$; in particular, $\sum_{m\geq1}a_m\rho_m<\infty$.

\emph{(d) The generating function and its zero.}
We define
\[
 C(z):=1+\sum_{m\geq1}a_m\frac{\rho_mz}{1-\rho_mz}.
\]
For $|z|\leq1$ and $m\geq2$, we have $\rho_m|z|\leq\rho_2=2^{\beta-3/2}<2^{-1/2}$, and hence
\[
 \Big|a_m\frac{\rho_mz}{1-\rho_mz}\Big|\leq\frac{a_m\rho_m}{1-2^{-1/2}}.
\]
The right-hand side is summable by (c), so the series over $m\geq2$ converges uniformly on the closed unit disk. Its limit is therefore continuous on the closed disk and analytic in the open disk. The remaining term $m=1$ has a single pole at $\rho_1^{-1}=2^{1/2-\beta}$, which lies in $(0,1)$ since $\beta>1/2$. Consequently, $C$ is continuous on $\{|z|\leq1\}\setminus\{\rho_1^{-1}\}$ and analytic in $\{|z|<1\}\setminus\{\rho_1^{-1}\}$.

Moreover, $C$ is the generating function of $(c_k)$. Indeed, for $|z|<\rho_1^{-1}$, we have $\rho_m|z|<1$ for all $m$, and we expand $\rho_mz/(1-\rho_mz)=\sum_{k\geq1}(\rho_mz)^k$. Since $a_m>0$, the resulting double series converges absolutely, because
\[
 \sum_{m\geq1}\sum_{k\geq1}a_m(\rho_m|z|)^k
 =\sum_{m\geq1}a_m\frac{\rho_m|z|}{1-\rho_m|z|}
 \leq\frac{|z|}{1-\rho_1|z|}\sum_{m\geq1}a_m\rho_m<\infty.
\]
Exchanging the order of summation and using \eqref{eq:coefficients}, we obtain
\[
 C(z)=1+\sum_{k\geq1}\Big(\sum_{m\geq1}a_m\rho_m^k\Big)z^k=1+\sum_{k\geq1}c_kz^k,
 \qquad |z|<\rho_1^{-1}.
\]
On the negative real axis, the definition of $C$ reads
\[
 C(-x)=1-\sum_{m\geq1}a_m\frac{\rho_mx}{1+\rho_mx},
 \qquad 0\leq x\leq1.
\]
For $\beta=0.99$, we have $a_1=1.99\,(2^{0.99}-1)>1.95$ and $\rho_1=2^{0.49}>1.4$. Since all terms with $m\geq2$ are nonnegative and $s\mapsto s/(1+s)$ is increasing, we obtain
\[
 C(-1)\leq1-\frac{a_1\rho_1}{1+\rho_1}<1-\frac{1.95\cdot1.4}{2.4}<0,
 \qquad C(0)=1.
\]
By continuity of $x\mapsto C(-x)$ on $[0,1]$, there exists $x_*\in(0,1)$ with $C(-x_*)=0$.

\emph{(e) Unboundedness of the coefficients.}
Prescribe $y_1=1$ and $y_i=0$ for $i>1$ in \eqref{eq:toeplitz}. Since the system is lower triangular with diagonal entries $c_0/\Gamma(\beta+2)\neq0$, it determines $x_1,x_2,\ldots$ successively and uniquely. Multiplying the $i$-th equation by $z^{i-1}$ and summing over $i$, the Cauchy product formula gives, with $X(z):=\sum_{j\geq1}x_jz^{j-1}$,
\[
 C(z)X(z)=\Gamma(\beta+2)\sum_{i\geq1}y_iz^{i-1}=\Gamma(\beta+2)
\]
as formal power series. Since $C$ is analytic near $z=0$ with $C(0)=1$, the series $X$ coincides with the Taylor series of $\Gamma(\beta+2)/C$, so the identity holds for analytic functions near $z=0$.
Now assume that $(x_j)$ were bounded. Then $X$ would be analytic on the unit disk. Since $\rho_1^{-1}=2^{1/2-\beta}$ is the only pole of $C$ in the unit disk, both sides of the identity are analytic on the connected set $\{|z|<1\}\setminus\{\rho_1^{-1}\}$, which contains $0$ and $-x_*$. The identity theorem then gives $C(-x_*)X(-x_*)=\Gamma(\beta+2)\neq0$, which contradicts $C(-x_*)=0$. Therefore,
\begin{equation}\label{eq:unbounded}
 M_N:=\max_{1\le j\le N}|x_j|\longrightarrow\infty.
\end{equation}

\emph{Step 2: From coefficients to the full norm.}
We show that for every cell $I_j=(t_{j-1},t_j)$ of a mesh $\TT$ of $(0,1)$ and every $q\in\mathcal{P}^0(\TT)$ with $q|_{I_j}=q_j$, there holds
\begin{equation}\label{eq:duality}
 h_j^{\beta+1/2}|q_j|
 \le C_\beta\norm{\RLint{\beta}q}_{L^2(0,1)}
\end{equation}
with a constant $C_\beta>0$ that is independent of the mesh.
To this end, fix $\hat\varphi\in C_c^\infty(0,1)$ with $\int_0^1\hat\varphi\,dt=1$, and define the bump $\varphi(t):=\hat\varphi((t-t_{j-1})/h_j)$, which is supported inside $I_j$ and satisfies $\int_{I_j}\varphi\,dt=h_j$. Denote by
\[
 J_{1-}^{\beta}\psi(s):=\frac{1}{\Gamma(\beta)}\int_s^1(t-s)^{\beta-1}\psi(t)\,dt,
 \qquad
 D_{1-}^{\beta}\varphi:=-\frac{d}{ds}J_{1-}^{1-\beta}\varphi
\]
the right-sided Riemann--Liouville integral and derivative on $(0,1)$. Fubini's theorem gives the fractional integration by parts formula $(\RLint{\beta}q,\psi)_{L^2(0,1)}=(q,J_{1-}^{\beta}\psi)_{L^2(0,1)}$, and since $\varphi$ is smooth with compact support in $(0,1)$, there holds $J_{1-}^{\beta}D_{1-}^{\beta}\varphi=\varphi$. Since $q=q_j$ on the support of $\varphi$, we obtain with $\psi:=D_{1-}^{\beta}\varphi$
\[
 h_j|q_j|=\Big|\int_{I_j}q\,\varphi\,dt\Big|
 =\big|(q,J_{1-}^{\beta}\psi)_{L^2(0,1)}\big|
 =\big|(\RLint{\beta}q,\psi)_{L^2(0,1)}\big|
 \le\norm{\RLint{\beta}q}_{L^2(0,1)}\norm{D_{1-}^{\beta}\varphi}_{L^2(0,1)}.
\]
The substitution $t=t_{j-1}+h_j\tau$ shows $D_{1-}^{\beta}\varphi(s)=h_j^{-\beta}(D_{-}^{\beta}\hat\varphi)\big((s-t_{j-1})/h_j\big)$, where $D_{-}^{\beta}\hat\varphi:=-\frac{d}{d\sigma}J_{1-}^{1-\beta}\hat\varphi$ is the right-sided derivative of $\hat\varphi$, considered as a function on $(-\infty,1)$. Hence,
\[
 \norm{D_{1-}^{\beta}\varphi}_{L^2(0,1)}\le h_j^{1/2-\beta}\norm{D_{-}^{\beta}\hat\varphi}_{L^2(-\infty,1)}=:C_\beta\,h_j^{1/2-\beta}.
\]
The constant $C_\beta$ only depends on $\beta$ and the fixed function $\hat\varphi$, and it is finite: $D_{-}^{\beta}\hat\varphi=J_{1-}^{1-\beta}(-\hat\varphi')$ is bounded, and for $\sigma<0$, the support of $\hat\varphi$ has positive distance $\delta$ to $\sigma=0$, so that
\[
 |D_{-}^{\beta}\hat\varphi(\sigma)|=\frac{\beta}{\Gamma(1-\beta)}\Big|\int_0^1(\tau-\sigma)^{-\beta-1}\hat\varphi(\tau)\,d\tau\Big|\le\frac{\beta\norm{\hat\varphi}_{L^1(0,1)}}{\Gamma(1-\beta)}(\delta+|\sigma|)^{-\beta-1},
\]
which is square integrable on $(-\infty,0)$. Combining the last three estimates proves \eqref{eq:duality}.

\emph{Step~3: Nested balanced meshes.}
Start from any uniform mesh of $(0,1)$ with width $H=1/M$. For $N\in\mathbb{N}$, let $\TT_N$ be the mesh obtained by subdividing the first cell $(0,H)$ into cells of lengths
\[
 \varepsilon_N,\ \varepsilon_N,\ 2\varepsilon_N,\ldots,
 2^{N-1}\varepsilon_N=H/2,
 \qquad \varepsilon_N=H2^{-N},
\]
which indeed add up to $\varepsilon_N+\varepsilon_N(1+2+\dots+2^{N-1})=2^N\varepsilon_N=H$, and by leaving the remaining cells unchanged. These meshes have the following properties:
\begin{itemize}
\item They are nested: bisecting the first cell $(0,\varepsilon_N)$ of $\TT_N$ gives two cells of length $\varepsilon_N/2=\varepsilon_{N+1}$, followed by cells of lengths $\varepsilon_N=2\varepsilon_{N+1}$, $2\varepsilon_N=4\varepsilon_{N+1}$, $\ldots$, which is exactly $\TT_{N+1}$.
\item They satisfy the comparability condition \eqref{eq:comparability}: inside $(0,H)$, neighboring lengths differ at most by the factor $2$, the last cell $(H/2,H)$ neighbors the cell $(H,2H)$ of length $H$, and all other neighboring cells have equal lengths.
\end{itemize}
We now construct $q_N\in\mathcal{P}^0(\TT_N)$ from left to right:
\begin{enumerate}
\item On the first cell $(0,\varepsilon_N)$, we set $q_N:=0$.
\item The following $N$ cells $I_j:=(2^{j-1}\varepsilon_N,2^{j}\varepsilon_N)$, $j=1,\ldots,N$, form a geometric chain as in Step~1 with $t_0=h_1=\varepsilon_N$, and $q_N$ vanishes before this chain. The coefficients $c_k$ in \eqref{eq:toeplitz} do not depend on $t_0$ and $h_1$, and the system is lower triangular. Hence, the first $N$ coefficients $x_1,\ldots,x_N$ from Step~1 solve the truncated system with $y_1=1$ and $y_i=0$ for $1<i\leq N$, and we set $q_N|_{I_j}:=h_j^{-\beta-1/2}x_j$.
\item On the remaining cells $K_1,\ldots,K_{M-1}$ of length $H$, ordered from left to right, we choose $r_l:=q_N|_{K_l}$ successively such that $\int_{K_l}\RLint{\beta}q_N\,dt=0$. By causality, this integral only depends on $q_N$ on the cells up to $K_l$, and by part (a) of Step~1 the coefficient of $r_l$ is $\int_{K_l}\RLint{\beta}\chi_{K_l}\,dt=H^{\beta+1}/\Gamma(\beta+2)>0$. Hence, each $r_l$ is uniquely determined by the previously chosen values of $q_N$.
\end{enumerate}
By causality, $\RLint{\beta}q_N=0$ on $(0,\varepsilon_N)$. Thus, the normalized cell averages of $\RLint{\beta}q_N$ equal $1$ on $I_1$ and $0$ on all other cells, and the remark at the beginning of Step~1 gives
\[
 \norm{\Pi_{\TT_N}\RLint{\beta}q_N}_{L^2(0,1)}^2
 =\sum_{K\in\TT_N}\norm{\Pi_{\TT_N}\RLint{\beta}q_N}_{L^2(K)}^2
 =\sum_{i=1}^N y_i^2=1.
\]
On the other hand, \eqref{eq:duality} applied to the cells $I_1,\ldots,I_N$ gives
\[
 \norm{\RLint{\beta}q_N}_{L^2(0,1)}
 \geq C_\beta^{-1}\max_{1\leq j\leq N}h_j^{\beta+1/2}\big|q_N|_{I_j}\big|
 =C_\beta^{-1}\max_{1\leq j\leq N}|x_j|
 =C_\beta^{-1}M_N.
\]
Since $q_N\neq0$, inserting $q=q_N$ into \eqref{eq:infsup} and using \eqref{eq:unbounded}, we conclude
\[
 \gamma_{\TT_N}
 \leq\frac{\norm{\Pi_{\TT_N}\RLint{\beta}q_N}_{L^2(0,1)}}{\norm{\RLint{\beta}q_N}_{L^2(0,1)}}
 \leq\frac{C_\beta}{M_N}\longrightarrow0
 \qquad(N\to\infty).
\]
Since $H$ was arbitrary, the starting uniform mesh can be as fine
as desired.
\end{document}